\documentclass[11pt,a4paper,twoside]{article}
\usepackage[T1]{fontenc}
\usepackage[utf8]{inputenc}
\usepackage{amsmath,amsthm,amssymb,mathtools}
\usepackage[sc]{mathpazo}
\usepackage[scaled=0.88]{helvet}
\usepackage[a4paper,inner=28mm,outer=28mm,top=26mm,bottom=26mm,
            headheight=23pt,headsep=6mm,footskip=12mm]{geometry}
\usepackage{microtype,xcolor,fancyhdr,titlesec,needspace,etoolbox}
\usepackage[unicode,pdfencoding=auto]{hyperref}
\definecolor{ink}{HTML}{182633}
\definecolor{accent}{HTML}{1B4C70}
\definecolor{slate}{HTML}{37404B}
\hypersetup{bookmarksopen=true,bookmarksopenlevel=1,colorlinks=true,linkcolor=accent,citecolor=accent,urlcolor=accent,
 pdftitle={The invariant subspace problem for contractions of spectral radius one},
 pdfauthor={Daniel Kmita and Carlos Lizama},
 pdfsubject={Invariant subspaces, fractional integration and contraction semigroups},
 pdfkeywords={invariant subspace, contraction, quasinilpotent operator, fractional integration, spectral arc, semigroup}}
\renewcommand\headrulewidth{0.35pt}
\renewcommand\headrule{\hbox to\headwidth{\color{accent!55}\leaders\hrule height \headrulewidth\hfill}}
\fancypagestyle{opening}{\fancyhf{}\renewcommand\headrulewidth{0pt}
  \fancyfoot[C]{\small\color{slate}\thepage}}
\titleformat{\section}{\large\sffamily\bfseries\color{ink}}{\textcolor{accent}{\thesection}}{.62em}{}
\titlespacing*{\section}{0pt}{12pt plus 2pt minus 2pt}{7pt}
\titleformat{\subsection}{\normalsize\sffamily\bfseries\color{ink}}{\thesubsection}{.52em}{}
\titlespacing*{\subsection}{0pt}{10pt plus 2pt minus 2pt}{4pt}
\newtheoremstyle{paper}{8pt plus 2pt minus 2pt}{6pt plus 1pt minus 1pt}{\itshape}{}
 {\bfseries\color{ink}}{.}{.52em}{\thmname{#1}\thmnumber{ #2}\thmnote{ \normalfont(#3)}}
\theoremstyle{paper}
\newtheorem{thm}{Theorem}

\newtheorem{cor}[thm]{Corollary}
\newtheorem{lem}{Lemma}[section]
\newtheorem{prop}[lem]{Proposition}
\newtheorem{corollarylocal}[lem]{Corollary}
\BeforeBeginEnvironment{lem}{\Needspace{8\baselineskip}}
\BeforeBeginEnvironment{prop}{\Needspace{7\baselineskip}}
\BeforeBeginEnvironment{corollarylocal}{\Needspace{7\baselineskip}}
\BeforeBeginEnvironment{thm}{\Needspace{7\baselineskip}}
\BeforeBeginEnvironment{cor}{\Needspace{7\baselineskip}}
\numberwithin{equation}{section}
\newcommand{\topic}[1]{\par\Needspace{3\baselineskip}\smallskip\noindent\textbf{\color{ink}#1.}\enspace\ignorespaces}
\newcommand{\C}{\mathbb C}
\newcommand{\R}{\mathbb R}
\newcommand{\BH}{\mathcal B}
\newcommand{\HH}{\mathcal H}
\newcommand{\F}{\mathcal F}

\newcommand{\ip}[2]{\langle #1,#2\rangle}
\newcommand{\norm}[1]{\lVert#1\rVert}
\DeclareMathOperator{\Lat}{Lat}
\DeclareMathOperator{\real}{Re}
\DeclareMathOperator{\supp}{supp}
\DeclareMathOperator{\sgn}{sgn}
\newcommand{\HS}{\mathrm{HS}}
\newcommand{\D}{\mathbb D}
\newcommand{\T}{\mathbb T}
\newcommand{\Triv}{\{\{0\},H\}}

\newcommand{\Pzero}{\mathcal P_0}
\newcommand{\ud}{\,\mathrm d}
\newcommand{\titletext}{The invariant subspace problem\\[2pt]for contractions of spectral radius one}
\title{\titletext}
\author{Daniel Kmita \and Carlos Lizama}
\date{}
\begin{document}
\thispagestyle{empty}
\pdfbookmark[1]{Title and abstract}{front}
{\noindent\fontsize{20}{24}\selectfont\sffamily\bfseries\color{ink}\titletext\par}
\vspace{11pt}
{\noindent\large\sffamily\bfseries Daniel Kmita\textsuperscript{1}\enspace
$\cdot$\enspace Carlos Lizama\textsuperscript{2}\par}
\vspace{18pt}
\noindent{\sffamily\bfseries Abstract}\par\nobreak
\noindent
We construct a contraction on a separable infinite-dimensional complex
Hilbert space with spectrum $\{1\}$ for which every nonzero vector is
cyclic. This answers the invariant subspace question studied by
Foia\c{s}, Pearcy and Sz.-Nagy for contractions of spectral radius one.
Brown, Chevreau and Pearcy proved that a contraction whose spectrum
contains the unit circle has a nontrivial closed invariant subspace.
We show that every nonempty proper compact subset of the circle occurs
as the peripheral spectrum of a contraction with no such subspace.
One can even require the interior spectrum to approach every point
of the prescribed set nontangentially. The construction uses fractional
integration to produce a quasinilpotent operator $Q$ with numerical
range in an arbitrarily narrow sector. For every nonconstant holomorphic
germ $f$ at zero, $f(Q)$ and $Q$ generate the same norm-closed unital
algebra. Each scalar resolvent coefficient between nonzero vectors
has infinite order along the positive real axis. We also construct a uniformly continuous contraction
semigroup whose operators first admit nontrivial closed invariant
subspaces at a prescribed positive time $\tau$. We characterize the sets
of positive times for which these operators share such a subspace.
\par
\medskip
{\small\noindent\textbf{\sffamily Mathematics Subject Classification (2020)}
\\[2pt]
Primary 47A15 \enspace$\cdot$\enspace Secondary 47A10, 47A12, 47A45, 47D06, 26A33\par}
\vspace{5pt}
\begingroup
\setcounter{tocdepth}{1}
\makeatletter
\renewcommand*\l@section{\@dottedtocline{1}{0em}{1.85em}}
\makeatother
\small\tableofcontents
\endgroup
\setcounter{tocdepth}{3}
\vfill
\noindent\rule{36mm}{.45pt}\par
\smallskip
{\small
\noindent\textsuperscript{1}\enspace Daniel Kmita\quad
\href{mailto:danieljkm77@gmail.com}{danieljkm77@gmail.com}\\
\hspace*{1em}Departamento de Matem\'atica, Universidade Federal de Santa Catarina,
Florian\'opolis, SC, Brazil\par
\smallskip
\noindent\textsuperscript{2}\enspace Carlos Lizama (corresponding author)\quad
\href{mailto:carlos.lizama@usach.cl}{carlos.lizama@usach.cl}\\
\hspace*{1em}Departamento de Matem\'atica y Ciencia de la Computaci\'on,
Universidad de Santiago de Chile,\\
\hspace*{1em}Santiago, Chile\quad
\href{https://orcid.org/0000-0002-9807-1100}{ORCID 0000-0002-9807-1100}\par}
\clearpage
\section{Introduction}\label{intro}
Let $H$ be a separable infinite-dimensional complex Hilbert space.
For $T$ in the algebra $\BH(H)$ of bounded operators on $H$, the closed linear span of the
orbit of a vector $x$ is the smallest closed $T$-invariant subspace
containing $x$. The invariant subspace problem asks whether one can
always choose $x\ne0$ so that this span is smaller than $H$. In the
terminology of Halmos \cite[p.~898]{halmos}, we call $T$ \emph{transitive} if this span equals $H$ for every
$x\ne0$, or equivalently if every nonzero vector is cyclic.

Multiplication by a nonzero scalar leaves all invariant subspaces
unchanged. Thus the general problem is already present among
contractions. A further restriction, studied by Foia\c{s}, Pearcy
and Sz.-Nagy in 1981 \cite[p.~273]{fps}, changes the question.

\medskip
\noindent\textbf{The spectral radius one problem.}
\emph{If $\norm C\le1$ and $r(C)=1$, must $C$ have a nonzero proper
closed invariant subspace?}
\medskip

The two assumptions together imply $\norm{C^n}=1$ for every $n\ge1$.
Equivalently, among contractions they require the spectrum to meet
the unit circle $\T$. A positive answer is known when $\sigma(C)$
contains all of $\T$, by a theorem of Brown, Chevreau and Pearcy
\cite[Corollary~1.2]{bcp}. We give a negative answer even when the
spectrum consists of a single point.

\begin{thm}\label{contraction}
There is a contraction $C\in\BH(H)$ such that
\[
   \sigma(C)=\{1\}
   \qquad\text{and}\qquad
   \overline{\operatorname{span}}\{C^k x:k\ge0\}=H
   \quad \text{for every }x\ne0.
\]
\end{thm}

\noindent
A normal operator with spectrum $\{1\}$ would be the identity.
In Theorem~\ref{contraction}, $1$ is not even an eigenvalue of $C$
or of its adjoint. An eigenvector of $C$ would give an invariant
line, and one of $C^*$ would give an invariant hyperplane. Moreover,
$C^n x$ and $(C^*)^n x$ both tend to zero for each $x\in H$, although
$\norm{C^n}=1$ for all $n$. Indeed, $\norm{C^n(I-C)}\to0$ by
Katznelson and Tzafriri \cite{kt}, and $I-C$ and $I-C^*$ both have
dense range.

The construction of $C$ requires simultaneous control of its norm
and its invariant subspaces. Section~\ref{reduction} explains why the
recent matrix constructions of transitive Hilbert space operators
encounter a trace obstruction here. We replace the matrices by
fractional integration operators with delayed perturbations. The
resulting operator has nonnegative real part and its Cayley transform
gives Theorem~\ref{contraction}.

The distinction between a point and the full circle raises a second
question. Which closed sets $K\subseteq\T$ are large enough that
\[
       K\subseteq\sigma(C)\quad\Longrightarrow\quad
       C\text{ has a nontrivial closed invariant subspace}
\]
for every contraction $C$ on $H$? We prove that \emph{the only such
set is the whole circle}. Indeed, for every nonempty proper compact
$K\subset\T$ we realize $K$ as the exact intersection $\sigma(C)\cap\T$
for a transitive contraction $C$ (Theorem~\ref{spectra}).
This holds, for instance, for a closed arc of length $2\pi-\varepsilon$
with $\varepsilon>0$ arbitrarily small. Even requiring the spectrum
inside the disk to approach every point of such an arc
nontangentially does not suffice. This answers the proper-arc question of Foia\c{s}, Pearcy
and Sz.-Nagy \cite[p.~274]{fps}.

There is a dynamical version of this distinction. Along a single
uniformly continuous contraction semigroup, the spectrum can grow
from a point to an arc and then cover the entire circle. We arrange
that the spectrum first covers the circle at precisely the first
positive time when a nontrivial invariant subspace appears. We also determine when
different times admit one in common (Theorems~\ref{time}
and~\ref{common}).

\newpage
\subsection{The full circle and proper arcs}\label{background}
One approach to the invariant subspace problem is to find enough
structure in the algebra generated by the operator to produce a
pair of nonzero vectors $x,y$ such that
\[           \ip{p(T)x}{y}=0\qquad(p\in\C[z]).
\]
The closed span of the orbit of $x$ is then orthogonal to $y$.
The use of vector functionals in Brown's proof for subnormal
operators \cite{brown} led to the development of dual algebra methods
in this problem \cite{bfp,cpbook}. For contractions, the geometry
of the spectrum provides a way of obtaining such functionals.
For example, suppose a pair $x,y$ represents evaluation at zero,
so that $\ip{p(C)x}{y}=p(0)$ for every polynomial $p$. If $C$ is
invertible, $Cx\ne0$ and $\ip{p(C)Cx}{y}=0$. We will use precisely
this argument after the transition in Theorem~\ref{time}.

In 1979 Brown, Chevreau and Pearcy \cite{bcp79} proved that an
invariant subspace exists if $\sigma(C)\cap\D$ is dominating for the
unit circle, where $\D$ denotes the open unit disk. In geometric
terms, almost every point of $\T$, with respect to arc length,
must be a nontangential limit of spectral points in $\D$. A sequence $z_j\to\zeta$ approaches
nontangentially if $|\zeta-z_j|/(1-|z_j|)$ stays bounded. The boundary characterization is due to Brown, Shields
and Zeller \cite{bsz}. Equivalently, $\sigma(C)\cap\D$ is a norming set for bounded
holomorphic functions on $\D$, in the sense that
\[
       \sup_{z\in\sigma(C)\cap\D}|h(z)|=\sup_{z\in\D}|h(z)|
                    \qquad(h\in H^\infty(\D)).
\]

Foia\c{s}, Pearcy and Sz.-Nagy \cite[p.~274]{fps} asked whether
domination of a \emph{proper arc} would suffice. They also showed why
this apparently local question bears on the entire spectral radius
one problem. A counterexample to that problem would have to be
completely nonunitary and have connected spectrum. Indeed, a unitary
part or a spectral separation would yield an invariant subspace.
After rotation the spectrum would contain $1$. Given a proper closed
arc $E$ of positive length centered at $1$, they construct a conformal
map $g$ of $\D$ into itself. For a counterexample $C$, the contractions
\[
                          C,\qquad g(C),\qquad g(g(C))
\]
have the same invariant subspaces. The spectrum of $g(C)$ meets
$\T$ exactly in $E$, and the spectrum of $g(g(C))$ inside $\D$
dominates $E$. Rotation gives any arc of the same length. Thus a
positive answer for even one such arc would imply a positive answer
for every contraction of spectral radius one.

In 1988 Brown, Chevreau and Pearcy \cite{bcp} dispensed with the
interior spectrum altogether for the full circle. Ambrozie and
M\"uller \cite[Theorem~A]{am} later proved the full-circle conclusion
for polynomially bounded operators on reflexive Banach spaces.
Here polynomial boundedness means that $\norm{p(T)}\le M\max_\T|p|$
with $M$ independent of $p$. On Hilbert space, contractions satisfy the inequality with $M=1$ by
von Neumann's inequality \cite{vn}, while Pisier \cite{pisier}
constructed polynomially bounded operators that are not similar to
contractions.

Theorem~\ref{contraction} and the 1981 construction answer the
proper-arc question negatively. In Proposition~\ref{radial} we obtain
more. For any nonempty proper compact $K\subset\T$ the realizing
contraction $R$ can be chosen so that
\[
 \sup_{\zeta\in K}\operatorname{dist}\big((1-s)\zeta,\sigma(R)\cap\D\big)
                      =O(s^2)\qquad(s\downarrow0).
\]
Thus even approximation at every point of the arc, with error of
smaller order than the distance to the circle, is insufficient.
For comparison, the full-circle theorem only requires the inclusion
$\T\subseteq\sigma(C)$, even when $\sigma(C)\cap\D=\varnothing$.

\newpage
\subsection{Why the norm constraint matters}\label{reduction}
Enflo \cite{enflo} constructed a transitive operator on a Banach
space and Read \cite{read85} produced one on $\ell^1$. Read
\cite{read97} later obtained quasinilpotent examples, that is, examples
with spectrum $\{0\}$. On Hilbert space we build on the coupled blocks of
Claude (Anthropic) (\href{https://hexagonmath.org/2612.00240v1}{Hexagon 2612.00240v1})
as presented by Badea (\href{https://hexagonmath.org/2612.00458v1}{Hexagon 2612.00458v1}).
Badea (\href{https://arxiv.org/abs/2612.11974v1}{arXiv:2612.11974v1, Theorem~A})
constructs transitive quasidiagonal quasinilpotents by successive
ampliations of nilpotent matrices. See also Nayak's construction
from cyclic nilpotents (\href{https://hexagonmath.org/2612.00541v2}{Hexagon 2612.00541v2}).

For any transitive quasinilpotent $N$, the operator $I-N$ is transitive
and has spectrum $\{1\}$. The difficulty in Theorem~\ref{contraction}
is the norm bound. If $\norm{I-N}>1$, scaling $I-N$ down to a
contraction moves the spectrum strictly inside the disk. There is
a further obstruction in the matrix construction. The
$C^*$-algebra obtained by closing the increasing union of matrix
algebras carries a faithful tracial state. In such
an algebra a power-bounded element with spectrum $\{1\}$ must equal
the identity (Section~\ref{trace}). Even a change of Hilbert space
norm by similarity therefore fails for $I-N$ and for the Cayley
transform of a nonzero $N$ in this algebra.

The Cayley transform also suggests a way to impose the norm bound
from the beginning. As observed in \cite[Section~4, Remark~(5)]{fps},
one can look for a transitive quasinilpotent $Q$ which is
\emph{accretive}, that is, $\real\ip{Qx}{x}\ge0$ for all $x$.
We take the inner product linear in its first variable. The identity
\begin{equation}\label{cayleyidentity}
 \norm{(I+Q)x}^2-\norm{(I-Q)x}^2=4\real\ip{Qx}{x}
\end{equation}
then makes $(I-Q)(I+Q)^{-1}$ a contraction.

The Volterra operator $Jf(t)=\int_0^t f(s)\ud s$ on $L^2(0,1)$
illustrates both the attraction and the difficulty of this idea.
It is quasinilpotent and $2\real\ip{Jf}{f}=|\int_0^1 f|^2$.
Yet each subspace of functions vanishing on $(0,a)$ is invariant,
and these are all its closed invariant subspaces
\cite[Example~3]{don}. More generally, compactness alone guarantees
a nontrivial invariant subspace \cite{ars}, and so does commutation
with a nonzero compact operator \cite{lom}. We use compact blocks
built from fractional integrals on successively longer intervals.
We embed $f$ as $(f,f)/\sqrt2$ on the doubled interval.
After many doublings the restriction to any fixed initial interval
has arbitrarily small norm. Thus the
functions vanishing on that interval form a dense set in the limit.

\subsection{One operator for all holomorphic germs}\label{generators}
Write $\Lat(X)$ for the lattice of closed invariant subspaces of $X$
and $\mathcal A(X)$ for the norm closure of the polynomials in $X$,
including constants. Thus $\Lat(X)=\Triv$ means that $X$ is transitive.
For a quasinilpotent $Q$, the value $f(Q)$ depends only on the germ of $f$ at zero,
that is, on its values in an arbitrarily small neighborhood of zero.

If $f'(0)\ne0$, the local inverse of $f$ recovers $Q$ from $f(Q)$ by
polynomial approximation. The simplest critical case, $f(z)=z^2$,
raises the question whether passing to a power can enlarge
the invariant subspace lattice of a transitive operator. On $\ell^1$,
Gallardo-Guti\'errez and Read \cite{gr} constructed a quasinilpotent
for which every nonconstant analytic germ gives a transitive operator.
For the Hilbert space operator below we recover $Q$ itself in norm
from each $f(Q)$, including at critical points.

Set $W(X)=\{\ip{Xx}{x}:\norm x=1\}$ and
$\Sigma_\omega=\{0\}\cup\{z\ne0:|\arg z|\le\omega\}$.
An operator $X$ is \emph{quasidiagonal} if some increasing sequence of
finite-rank orthogonal projections $D_n$ converges strongly to $I$ and
$\norm{D_nX-XD_n}\to0$. We put $\log^+s=\max(0,\log s)$ for $s>0$
and $\log^+0=0$.

\begin{thm}\label{main}
For every $0<\omega<\pi/2$ there is a transitive quasidiagonal
quasinilpotent $Q\in\BH(H)$ with $\norm Q=1$ and
$W(Q)\subseteq\Sigma_\omega$ such that
\[
              \mathcal A(f(Q))=\mathcal A(Q)
\]
for every nonconstant holomorphic germ $f$ at zero. For all $x,y\ne0$
and every $p>0$,
\begin{equation}\label{growth}
 \limsup_{r\to+\infty}
 \frac{\log^+|\ip{(I-rQ)^{-1}x}{y}|}{r^p}=\infty .
\end{equation}
\end{thm}

\noindent
For example, $Q$ is a norm limit of polynomials in $Q^2+Q^3$.
The same $Q$ works for all the germs. The growth assertion holds
for each scalar coefficient, even when the two vectors are orthogonal.
In \eqref{scalarfull} we prove the corresponding assertion after each
change of variable, along a ray determined by its leading coefficient.

There is a reason to expect large resolvents here. A theorem of
Atzmon \cite{atz} would give a nontrivial hyperinvariant subspace
under the upper bound $\norm{(\lambda I-Q)^{-1}}\le M e^{c/|\lambda|}$
near zero (Section~\ref{accretivity}). The estimate \eqref{growth}
detects growth beyond every finite order on one ray and for every
pair of nonzero vectors.

\Needspace{6\baselineskip}
\pdfbookmark[3]{Proof of Theorem A}{proofA}
\begin{proof}[Proof of Theorem~\ref{contraction} assuming Theorem~\ref{main}]
Put $C=(I-Q)(I+Q)^{-1}$. Since $\sigma(Q)=\{0\}$, the inverse exists,
$\sigma(C)=\{1\}$ and \eqref{cayleyidentity} gives $\norm C\le1$.
In fact the algebra equality for this map follows directly from
\[
 (I+Q)^{-1}=\sum_{j\ge0}(-Q)^j,\qquad
 (I+C)^{-1}=\frac12\sum_{j\ge0}\left(\frac{I-C}{2}\right)^j .
\]
Both series converge in norm by the spectral radius formula. Since
$Q=(I-C)(I+C)^{-1}$, we get $\mathcal A(C)=\mathcal A(Q)$ and
$\Lat(C)=\Lat(Q)$. The same projections give quasidiagonality of $C$
by polynomial approximation.
\end{proof}

\noindent
One can also quantify the decay of the differences $C^n-C^{n+1}$
discussed above. For our Cayley transforms their norm is $O(n^{-1})$ by the Ritt
estimate of Proposition~\ref{rittprop} and \cite{lyu99,nz}.
The resolvent constant in that estimate can be arbitrarily close to
one, the value that forces the operator to be the identity.

The same sector also controls fractional solution families.
For $\alpha>0$ put $E_\alpha(z)=\sum_{k\ge0}z^k/\Gamma(1+\alpha k)$.
At order one the family below is the semigroup $e^{-tQ}$.

\begin{cor}\label{app}
Let $Q$ be as in Theorem~\ref{main}. For $0<\alpha\le 2-2\omega/\pi$
and $t>0$, the operator $S_\alpha(t)=E_\alpha(-t^\alpha Q)$ is a transitive
contraction of norm one with spectrum $\{1\}$. For each such $\alpha$,
both $S_\alpha(t)$ and $S_\alpha(t)^*$ converge strongly to zero as
$t\to\infty$.
\end{cor}

\noindent
By choosing the angle we can cover any given interval
$0<\alpha\le\alpha_0<2$ with a single $Q$. Section~\ref{evolution}
explains the angular endpoint and the obstruction at order two.

\subsection{The full spectrum and its intersection with the circle}\label{circleresults}
Two distinct points of $\T$ cannot be the entire spectrum of a
transitive operator, since a Riesz projection would separate them.
They can, however, be its only spectral points on the unit circle.
The rest of the spectrum can join them through the open disk.
This distinction leads to two different classifications.

\begin{thm}\label{spectra}
The following two classifications hold on $H$.
\begin{enumerate}\setlength{\itemsep}{3pt}\setlength{\topsep}{4pt}
\item[\textup{(i)}] A subset $E$ of $\T$ is the entire spectrum of a
transitive contraction if and only if $E$ is a singleton or a nondegenerate
proper closed arc.
\item[\textup{(ii)}] A subset $K$ of $\T$ is of the form
$\sigma(T)\cap\T$ for a transitive contraction $T$ of spectral radius one
if and only if $K$ is nonempty, compact and properly contained in $\T$.
\end{enumerate}
In both parts the realizing contraction can be chosen with
$T^n x,(T^*)^n x\to0$ for every $x\in H$.
\end{thm}

\noindent
The conformal map in \cite[p.~274]{fps} prescribes the intersection
with $\T$ and preserves the invariant subspaces for a proper arc.
Its construction uses weak polynomial approximation, in the setting
of Sarason's work on weak-star generators \cite{sar}. The extra
information $\sigma(C)=\{1\}$ in Theorem~\ref{contraction} lets us
exclude every interior spectral point after the first conformal map.
We can then deform the resulting arc so that precisely the desired
compact set remains on $\T$. A different realization gives the
interior approximation in Proposition~\ref{radial}.

\subsection{From the square of an operator to a continuous parameter}
In the discussion of his third problem, Halmos \cite[p.~898]{halmos}
asked whether $T$ must have a nontrivial invariant subspace whenever
$T^2$ has one. Foia\c{s}, Jung, Ko and Pearcy \cite[Problem~(R)]{fjkp}
investigated the relation of this question to the general invariant
subspace problem. On $\ell^1$, Read \cite{read86} gave an example
where transitivity is lost at the second power. For quasinilpotents
the distinction between squaring and taking a shifted square is
important. Contino and Gallardo-Guti\'errez \cite{cg} treat powers
of $T-\lambda I$ with $\lambda\ne0$, where the polynomial is locally
invertible at zero.

Once Theorem~\ref{contraction} is available, the argument of
\cite[Corollary~2]{fps} already gives a transitive contraction whose
square has an invariant subspace. The enrichment of the lattice of
the square was studied further by Foia\c{s} and Pearcy \cite{fp}.
For recent quasinilpotent examples see
\href{https://hexagonmath.org/2612.00726v1}{Sendall, Theorem~2.1},
and Section~\ref{transition}. We pass from a pair of powers to
a continuous parameter. For any prescribed $\tau>0$, we construct a
semigroup whose operators are transitive for $0<t<\tau$ and have
nontrivial invariant subspaces for every $t\ge\tau$.

The geometry of Theorem~\ref{spectra}\textup{(i)} gives a way to
choose the time. Map the disk to a rectangle lying to the left of
the imaginary axis, and place the spectrum of the generator on the vertical
edge of length $2\pi/\tau$ on that axis. The map $z\mapsto e^{tz}$
is one-to-one on the closed rectangle for $0<t<\tau$. At $t=\tau$
the edge first covers $\T$. The full-circle theorem of Brown,
Chevreau and Pearcy now supplies invariant subspaces.

\begin{thm}\label{time}
For each $\tau>0$ there is a bounded operator $A$ generating a uniformly
continuous contraction semigroup $S(t)=e^{tA}$ with
\[
 \sigma(A)=i[-\pi/\tau,\pi/\tau],\qquad
 \sigma(S(t))=\{e^{is}:|s|\le \pi t/\tau\}\qquad(t\ge0).
\]
Both $S(t)$ and $S(t)^*$ tend strongly to zero as $t\to\infty$.
For $0<t<\tau$, $S(t)$ is transitive. For $t\ge\tau$ there is a
closed $S(t)$-invariant subspace $M_t$ such that
\[
 \{0\}\subsetneq S(t)^{j+1}M_t\subsetneq S(t)^j M_t\subsetneq H
                    \qquad(j\in\mathbb Z),
\]
with successive quotients of dimension one. For every $t>0$, $S(t)$
has only trivial closed hyperinvariant subspaces.
\end{thm}

\noindent
For any integer $m\ge2$, take $\tau=m$ and $V=S(1)$. Then $V^k$
is transitive exactly for $1\le k<m$ among positive powers.

Throughout this transition the semigroup and its adjoint remain strongly stable. The spectrum of the
generator fills an interval on the imaginary axis, so the countability
hypothesis in the classical stability theorem of Arendt and Batty
\cite{ab} and Lyubich and V\~u \cite{lv} is unavailable here.

A hyperinvariant subspace is invariant under every operator commuting
with the given operator. For $t\ge\tau$ the new invariant subspaces
cannot be shared by the whole semigroup, since $S(\tau/2)$ is
transitive. The next theorem identifies the sets of times for which
a common nontrivial invariant subspace exists.

\begin{thm}\label{common}
Let $S$ be as in Theorem~\ref{time} and let $\varnothing\ne\Lambda\subset(0,\infty)$.
The operators $S(t)$, $t\in\Lambda$, have a common nonzero proper closed
invariant subspace if and only if the additive subgroup of $\R$ generated
by $\Lambda$ is $d\mathbb Z$ for some $d\ge\tau$.
\end{thm}

\noindent
For example, $S(2\tau)$ and $S(3\tau)$ share a nontrivial invariant
subspace. The operators $S(\tau)$ and $S(3\tau/2)$ each have such
subspaces but have none in common. Their times generate
$(\tau/2)\mathbb Z$. Section~\ref{timesets} also answers the inverse
question of determining all the times that preserve a fixed subspace.

\subsection{Outline of the proof}\label{outline}
To prove Theorem~\ref{main} we need, for every pair $x,y\ne0$, a
polynomial $p$ with $\ip{p(Q)x}{y}\ne0$. At each finite stage such
a test fails for some pairs, since the block has a whole chain of
invariant subspaces. We explain how the obstruction disappears in
the limit.

\topic{Two halves of an interval}
A vector $x$ is embedded in the next interval as $(x,x)/\sqrt2$.
First we need independent polynomial actions on the two copies.
Small opposite rotations of a block separate its two resolvents.
We approximate this direct sum by a new block on the doubled interval,
with a second delayed perturbation. Its fractional integral acts across
the midpoint. A support argument shows that the first half can now
be detected from the second (Sections~\ref{block}--\ref{support}).

\topic{Two indices and one limit}
Choose a stage $n$ at which the two given vectors can be detected.
The size of the pairing can be very small. Keeping $n$ fixed, repeat
the vectors up to a later stage $N$ and combine the tests on all copies
into a single polynomial. The accumulated error stays below a fixed
fraction of the pairing. The projection error and the final perturbation
error tend to zero as $N$ increases (Sections~\ref{induct}--\ref{passage}).

\topic{Recovering the operator}
If $Q$ lay outside $\mathcal A(f(Q))$, Hahn--Banach would give a
functional vanishing on that algebra but detecting $Q$. It would
annihilate the resolvent of every scalar multiple of $f(Q)-f(0)I$.
We exclude this by forcing growth along a suitable ray. To handle all
germs with a single $Q$, we choose finitely many radii for each of
a sequence of compact families of germs and functionals
(Lemma~\ref{ray} and Section~\ref{witness}).

\topic{Common invariant subspaces}
Invariance is preserved under addition of times, whereas the criterion
in Theorem~\ref{common} involves subtraction as well. For two times
with irrational ratio we count zeros of entire functions of exponential
type. For commensurable finite sets, the semigroup of sums contains
all sufficiently large multiples of the group generator. This allows
one to recover the infinitesimal generator by polynomial approximation
whenever the group step is smaller than $\tau$.

Sections~\ref{apps} and~\ref{evolution} treat the Cayley transforms and
Mittag--Leffler families. Sections~\ref{arcs}--\ref{timesets} give the
spectral realizations and the proofs of Theorems~\ref{spectra}--\ref{common}.

\clearpage
\section{Fractional integration with a strict delay}\label{block}
For $L>0$ let $K_L=L^2(0,L)$ and let $K_L[a]$ consist of functions vanishing
almost everywhere on $(0,a)$, with $K_L[a]=\{0\}$ for $a\ge L$.
An operator $A$ is \emph{causal} if $A K_L[a]\subset K_L[a]$ for all $a\ge0$.
A delay of $\delta>0$ means $A K_L[a]\subset K_L[a+\delta]$.
Delays add under composition, counting a causal factor as having delay zero.

For $\beta>0$ define the Riemann--Liouville integral by
\[
 (J^\beta f)(t)=\frac1{\Gamma(\beta)}
                 \int_0^t (t-u)^{\beta-1} f(u)\ud u,\qquad J=J^1,\quad J^0=I .
\]
Causality follows from the upper limit of integration. For $\beta,\gamma>0$
the beta integral and Young's inequality give
\[
 J^\beta J^\gamma=J^{\beta+\gamma},\qquad
 \norm{J^\beta}\le\frac{L^\beta}{\Gamma(1+\beta)}.
\]
Indeed, the integral in the composition kernel is
\[
 \int_u^t(t-v)^{\beta-1}(v-u)^{\gamma-1}\ud v
 =(t-u)^{\beta+\gamma-1}\frac{\Gamma(\beta)\Gamma(\gamma)}
                                  {\Gamma(\beta+\gamma)}.
\]
The norm bound is the $L^1(0,L)$ norm of the kernel. Removing the strip
$0<t-u<\varepsilon$ leaves a Hilbert--Schmidt kernel. The discarded
part has operator norm at most $\varepsilon^\beta/\Gamma(1+\beta)$.
Thus $J^\beta$ is compact even for $\beta\le1/2$. Moreover,
$\norm{(J^\beta)^n}^{1/n}\le L^\beta/\Gamma(1+n\beta)^{1/n}\to0$
by Stirling's formula.

\topic{The numerical range}
Extend each $f\in K_L$ by zero. Write
$\widehat f(\xi)=(2\pi)^{-1/2}\int_\R e^{-it\xi}f(t)\ud t$.
For $0<\beta<1$ we have
\begin{equation}\label{fourier}
 \ip{J^\beta f}{f}
 =\int_\R |\xi|^{-\beta}e^{-i\,\sgn(\xi)\pi\beta/2}
                           |\widehat f(\xi)|^2\ud\xi .
\end{equation}
To justify this identity, convolve on $\R$ with the kernel
$\mathbf1_{(0,\infty)}(t)e^{-\rho t}t^{\beta-1}/\Gamma(\beta)$,
where $\rho>0$. Its multiplier is $(\rho+i\xi)^{-\beta}$, with
the principal branch. Plancherel's theorem gives the corresponding
pairing with $f$. On the time side it suffices to pass to the limit in
$L^1(0,L)$ for the kernels, since both arguments of the pairing are
restricted to $(0,L)$. On the Fourier side,
\[
 |(\rho+i\xi)^{-\beta}|\,|\widehat f(\xi)|^2
 \le |\xi|^{-\beta}|\widehat f(\xi)|^2 \qquad(\xi\ne0).
\]
The majorant is integrable near zero since $\widehat f$ is bounded,
and away from zero since $\widehat f\in L^2(\R)$. Letting $\rho\downarrow0$
gives \eqref{fourier}. In particular $W(J^\beta)\subset\Sigma_{\pi\beta/2}$
by convexity of the sector.

\topic{The delayed perturbation}
A \emph{block} on $K_L$ is an operator $B=cJ^{1/m}+R$ with $c>0$ and
an integer $m\ge2$, where $R$ is a finite sum of maps
$f\mapsto\ip{f}{v}u$ with $u,v\in C_c^\infty(0,L)$ and
$\inf\supp u-\sup\supp v\ge\delta$ for a common $\delta>0$.
The zero sum is allowed. If $f\in K_L[a]$ and a coefficient $\ip{f}{v}$
is nonzero, then $\sup\supp v\ge a$ and the corresponding $u$ vanishes
on $(0,a+\delta)$. Thus $R$ has delay $\delta$.

\begin{lem}\label{est}
Every block $B$ is compact, causal and quasinilpotent. If
$\pi/(2m)<\eta<\pi/2$ and $0<\ell<\min(L,\delta)$, then
\begin{align}
 \sup_{z\ne0,\ |\arg z|\ge\eta}\norm{(I-zB)^{-1}}&<\infty,\label{bound}\\
 \norm{(I-rB)^{-1}}&\ge 2^{-1/2}\exp((cr)^m\ell/2)
                           \qquad(r>0).\label{lower}
\end{align}
\end{lem}
\begin{proof}
The two summands are compact and causal. Put $U=cJ^{1/m}$ and
$G(z)=(I-zU)^{-1}$. Quasinilpotence of $U$ gives a norm-convergent
power series for $G(z)$ on the whole plane. In particular, $G(z)$
preserves every $K_L[a]$. Thus $G(z)R$ maps $K_L[a]$ into
$K_L[a+\delta]$ for every $a\ge0$, so $(G(z)R)^k=0$ for $k\delta\ge L$.
The order of the factors is fixed by the identities
\[
 \begin{aligned}
 I-zB&=(I-zU)(I-zG(z)R),\\
 (I-zB)^{-1}&=\sum_{j=0}^{k-1}\big(zG(z)R\big)^jG(z).
 \end{aligned}
\]
This proves quasinilpotence of $B$ without any commutation assumption on
$U$ and $R$.

\topic{The upper bound}
For $|\arg z|\ge\eta$ and $\norm x=1$,
\[
 \norm{(I-zU)x}\ge|1-z\ip{Ux}{x}|
 \ge\operatorname{dist}(1,z\Sigma_{\pi/(2m)})
 \ge\sin\big(\eta-\pi/(2m)\big).
\]
Thus $G(z)$ is uniformly bounded there. To control the extra factor $z$
in $zG(z)R$, write $Rf=\sum_j\ip{f}{v_j}u_j$ and set
\[
    Df=c^{-1}\sum_j\ip{f}{v_j}J^{1-1/m}u_j'.
\]
Since $u_j(0)=0$, we have $Ju_j'=u_j$, whence $UD=R$.
Now $zG(z)R=(G(z)-I)D$ is uniformly bounded. The sum for the inverse
has a fixed number of terms, which proves \eqref{bound}.

\topic{Growth on the positive ray}
Take $f=\mathbf1_{(0,\ell)}$. Every product in the expansion of $B^k$
containing $R$ vanishes on $(0,\ell)$ because $\ell<\delta$.
The remaining term is $c^kJ^{k/m}f$. For $r>0$ the terms are
nonnegative on this interval, so retaining just $k=mj$ gives
\[
 ((I-rB)^{-1}f)(t)=\sum_{k\ge0}\frac{(cr)^k t^{k/m}}{\Gamma(1+k/m)}
   \ge\sum_{j\ge0}\frac{(cr)^{mj}t^j}{j!}=e^{(cr)^m t}.
\]
The scalar series converges uniformly on $[0,\ell]$ and represents the
restricted resolvent vector almost everywhere. On $(\ell/2,\ell)$
the last expression is at least $e^{(cr)^m\ell/2}$. Divide the resulting
$L^2$ lower bound by $\norm f=\sqrt\ell$ to obtain \eqref{lower}.
\end{proof}

\subsection{Growth of scalar resolvent coefficients}\label{scalar}
The lower estimate in \eqref{lower} uses a special vector. To recover
$Q$ from a function with a critical point we will need growth detected
by an arbitrary functional that does not annihilate all positive powers.
Write $\mathcal R_X(z)=(I-zX)^{-1}$ for a quasinilpotent $X$.
A germ tangent to the identity means a holomorphic germ
$h(w)=w+O(w^2)$ at zero.

\begin{lem}\label{ray}
Let $X$ be a block of order $1/m$ or its image under a unital
isometric $*$-homomorphism. Suppose $1\le d\le n<m$ are integers,
$h$ is tangent to the identity and $\ell$ is a bounded complex-linear
functional on the ambient operator algebra with $\ell(X^j)\ne0$
for some $j\ge1$. There are arbitrarily large $r>0$ such that
\[
       \big|\ell\big((I-r^d h(X)^d)^{-1}\big)\big|>\exp(r^n).
\]
\end{lem}
\begin{proof}
\topic{Growth in the plane}
There is a constant $K$ depending on $X$ such that
$\norm{\mathcal R_X(z)}\le K\exp(K|z|^m)$. Indeed, in the series
for $G$ in Lemma~\ref{est}, group the terms by $k=mj+s$, $0\le s<m$.
The bound on $J^{k/m}$ and
$\Gamma(1+j+s/m)\ge\Gamma(1+s/m)j!$ give
\[
 \norm{G(z)}
 \le e^{L(c|z|)^m}\sum_{s=0}^{m-1}
      \frac{(c|z|)^s L^{s/m}}{\Gamma(1+s/m)} .
\]
The finite sum for $\mathcal R_X$ preserves the asserted growth bound.
The estimates pass to the indicated images by the homomorphism property.

\topic{Changing the variable}
Put $Y=h(X)$. Its spectrum is $\{0\}$. For large $|z|$ let $v=h^{-1}(1/z)$
using the local inverse at zero. Define
\[
 b_v(w)=\frac{h(v)-h(w)}{v-w}\frac{v}{h(v)},\qquad
 I-zY=(I-X/v)b_v(X),
\]
with the removable value at $w=v$. On a fixed sufficiently small closed
disk about zero the divided differences converge uniformly, and
$b_v(w)\to h(w)/w$, with value one at zero. By the contour calculus
$b_v(X)$ converges in norm to an invertible operator, so its inverses
stay bounded. Since $1/v=z+O(1)$, the factorization gives a bound
$K'\exp(K'|z|^m)$ for $\norm{\mathcal R_Y(z)}$. It also gives
boundedness on $|\arg z|\ge\eta$ for every $\eta>\pi/(2m)$, by applying
\eqref{bound} at $1/v$ with a slightly smaller angle and using continuity
on the remaining compact set.

\topic{Growth on one ray}
The entire function $F(z)=\ell(\mathcal R_Y(z))$ is nonconstant.
Otherwise $\ell(Y^k)=0$ for all $k\ge1$, and the Taylor series of
$(h^{-1})^j$ at $Y$ would give $\ell(X^j)=0$. Here the series
converges in norm since $\norm{Y^k}^{1/k}\to0$.
Choose
\[
        \frac{\pi}{2m}<\eta<\min\left\{\frac{\pi}{m},\frac{\pi}{2n}\right\}.
\]
Suppose $|F(r)|\le C\exp(r^n)$ for $r\ge0$. In each of the sectors
between the positive ray and $\arg z=\pm\eta$, the function
$F(z)\exp(-z^n)$ is bounded on both edges since $\cos(n\eta)>0$.
Its growth exponent $m$ is strictly less than $\pi/\eta$. The
Phragm\'en--Lindel\"of principle bounds it in each sector. Hence
$|F(z)|\le C'\exp(|z|^n)$ on $|\arg z|\le\eta$. Apply the same principle
to $F$ on this full sector. Its two edges are bounded and now
$n<\pi/(2\eta)$. The exterior estimate and Liouville's theorem would
make $F$ constant.

\topic{Selecting multiples of $d$}
Let $\xi=e^{2\pi i/d}$. Averaging the power series gives
\[
 \ell\big((I-r^dY^d)^{-1}\big)=\frac1d\sum_{k=0}^{d-1}F(r\xi^k).
\]
All terms with $k\ne0$ are uniformly bounded since their angular distance
from the positive ray is at least $2\pi/d>\eta$. If the conclusion failed,
this identity would bound $|F(r)|$ by a constant times $\exp(r^n)$
for large $r$ and hence on the whole ray. This is the contradiction
just obtained.
\end{proof}

\clearpage
\section{Approximation within the numerical range constraint}\label{approxsec}
Fix $0<\omega<\pi/2$ for the rest of the construction. We will need
two small rotations of a block. We choose their angle greater than
$\pi/(2m)$ while keeping both numerical ranges in $\Sigma_\omega$.

\begin{lem}[Sectorial approximation]\label{approx}
Let $A$ be compact and causal on $K_L$ with $W(A)\subset\Sigma_\omega$.
For every $h>0$ there exist $0<\theta<\pi/4$ and a block $B$ such that
\[
 \frac{\pi}{2m}<\theta,\qquad
 W(e^{i\psi}B)\subset\Sigma_\omega,\qquad
 \norm{e^{i\psi}B-A}<h\qquad(\psi=0,\theta,-\theta).
\]
One can choose $\theta$ arbitrarily small and subsequently take $m$ arbitrarily large.
\end{lem}
\begin{proof}
We choose the size $c$ of the fractional integral and the angle $\theta$
first. We then approximate $A$ by a delayed operator $R$. Only after the
input and output functions of $R$ have been fixed do we choose $m$.

\topic{A finite-rank approximation with delay}
Put $\phi=\pi/2-\omega$ and $s=\sin\omega$. Choose $0<c<h/8$ and
$0<\theta<\min(\omega/4,\pi/4)$ so that $|e^{i\theta}-1|\norm A<cs/32$.
Let $S_d$ be right translation by $d$ with zero filling on $(0,L)$.
Since $S_d\to I$ strongly and $\norm{S_d}\le1$, convergence is uniform
on the compact closure of the image under $A$ of the unit ball.
Choose $d>0$ with $\norm{S_d A-A}<cs/64$.

Partition $(0,L)$ into intervals of length less than $d/3$. If the matrix
entry of $S_dA$ from $(a,b)$ to $(u,v)$ is nonzero, causality gives
$v>a+d$. Therefore
\[
                  u-b=(v-a)-(v-u)-(b-a)>d/3.
\]
Each entry is compact. Approximate the nonzero entries by finite sums
of rank-one maps with smooth input and output functions compactly
supported in their respective intervals. This is possible by density
of test functions on each interval and norm density of finite-rank
operators among compact operators. The sum of all entrywise errors can
be made smaller than $cs/64$. Hence the resulting $R$ has delay at
least $d/3$ and $\norm{R-A}<cs/32$.

\topic{Where a negative contribution can occur}
For $\psi\in\{0,\theta,-\theta\}$ we have
$\norm{e^{i\psi}R-A}\le\norm{R-A}+|e^{i\psi}-1|\norm A<cs/16$.
Let $F$ be the span of all input and output functions just chosen
and $P$ the orthogonal projection onto $F$. Then $R=PRP$. For
$\sigma=\pm1$ the sector condition gives
$\real\ip{e^{i\sigma\phi}APf}{Pf}\ge0$. Comparing on $Pf$ gives
\begin{equation}\label{neg}
 \real\ip{e^{i(\sigma\phi+\psi)}Rf}{f}
 =\real\ip{e^{i(\sigma\phi+\psi)}RPf}{Pf}
 \ge-\frac{cs}{16}\norm{Pf}^2 .
\end{equation}

\topic{A uniform estimate on the fixed subspace}
For $0<\beta<1$ write
\[
 a_\beta(v)=\int_\R|\xi|^\beta|\widehat v(\xi)|^2\ud\xi,\qquad
 b_\beta(f)=\int_\R|\xi|^{-\beta}|\widehat f(\xi)|^2\ud\xi .
\]
If $e_1,\ldots,e_q$ is an orthonormal basis of $F$, each matrix entry
$\int_\R|\xi|^\beta\widehat e_j(\xi)\overline{\widehat e_k(\xi)}\ud\xi$
tends to $\delta_{jk}$ as $\beta\downarrow0$. Indeed, the weight is bounded
by $1+|\xi|$ and the Fourier transforms are rapidly decreasing.
Since $q$ is fixed, entrywise convergence implies norm convergence.
Consequently $a_\beta(v)\le2\norm v^2$ for all $v\in F$ once $\beta$
is small enough. By Plancherel and weighted Cauchy--Schwarz,
\[
 \norm{Pf}^2
 =\sup_{\substack{v\in F\\\norm v\le1}}|\ip{f}{v}|^2
 \le b_\beta(f)\sup_{\substack{v\in F\\\norm v\le1}}a_\beta(v)
 \le 2b_\beta(f)\qquad(f\in K_L).
\]
The estimate also holds when $F=\{0\}$.

\topic{Choice of the order}
Take $\beta=1/m$ so small that the last bound holds,
$\pi\beta/2<\theta$ and $\norm{J^\beta}\le2$. The norm bound follows
from $L^\beta/\Gamma(1+\beta)\to1$. Since
$|\sigma\phi+\psi|+\pi\beta/2\le\pi/2-\omega/2$, \eqref{fourier} gives
\[
 \real\ip{e^{i(\sigma\phi+\psi)}J^\beta f}{f}
 \ge\sin(\omega/2)b_\beta(f)\ge (s/4)\norm{Pf}^2 .
\]
For $B=cJ^\beta+R$, using \eqref{neg} and $\norm{Pf}^2\le2b_\beta(f)$ gives
\[
 \real\ip{e^{i(\sigma\phi+\psi)}Bf}{f}
 \ge c\sin(\omega/2)b_\beta(f)-\frac{cs}{16}\norm{Pf}^2
 \ge\frac{3cs}{8}b_\beta(f)\ge0.
\]
The two signs give the sector inclusion. Finally
$\norm{e^{i\psi}B-A}\le2c+cs/16<h$. All the requirements on $m$
hold for every sufficiently large integer.
\end{proof}

\noindent
Although $J^\beta\to I$ strongly, compactness precludes convergence in norm.
The possible loss in \eqref{neg} depends only on $Pf$, so the estimate
on $F$ suffices even for inputs with a large component in $F^\perp$.

\section{Polynomial approximation on two adjacent intervals}\label{mergeSec}
Write $\Pzero=z\C[z]$ for the polynomials with zero constant term.
This restriction will ensure compactness of the polynomial tests.
\begin{lem}[Separation]\label{separate}
For the block and angle of Lemma~\ref{approx}, put
$B_-=e^{-i\theta}B$, $B_+=e^{i\theta}B$ and $D=B_-\oplus B_+$.
For every $p_-,p_+\in\Pzero$,
\[
 p_-(B_-)\oplus p_+(B_+)\ \in\
 \overline{\{q(D):q\in\Pzero\}}^{\,\norm{\cdot}} .
\]
\end{lem}
\begin{proof}
Work in the direct sum of two copies of $\BH(K_L)$ with the maximum norm.
Suppose a continuous linear functional $(\ell_-,\ell_+)$ vanishes on every
pair $(q(B_-),q(B_+))$, $q\in\Pzero$. The functions
\[
 F_\pm(z)=\ell_\pm\big((I-zB_\pm)^{-1}-I\big)
\]
are entire. The coefficient of $z^j$, $j\ge1$, in $F_-+F_+$ is
$\ell_-(B_-^j)+\ell_+(B_+^j)=0$ by the choice $q(z)=z^j$.
Both constant terms vanish, so $F_-=-F_+$. Choose
$\pi/(2m)<\eta<\theta$. By \eqref{bound}, $F_-$ is bounded outside the
sector about angle $\theta$ of half-angle $\eta$, and $F_+$ is bounded
outside the corresponding sector about $-\theta$. These sectors are
disjoint away from zero. Hence $F_-=-F_+$ is bounded everywhere, and
vanishes at zero. Liouville's theorem gives $F_\pm=0$. Each $\ell_\pm$
therefore annihilates every positive power of its own block.
Thus the functional vanishes on $(p_-(B_-),p_+(B_+))$ for independent
choices of $p_-,p_+$. Hahn--Banach gives the norm closure assertion.
\end{proof}

\Needspace{14\baselineskip}
\begin{prop}[Doubling the interval]\label{step}
Let $A$ satisfy the hypotheses of Lemma~\ref{approx} on $K_L$.
Given $h,\gamma>0$ and a finite set $\F\subset\Pzero$, there is a
block $A'$ on $K_{2L}=K_L\oplus K_L$ with
\[
 W(A')\subset\Sigma_\omega,\qquad \norm{A'-(A\oplus A)}<h
\]
such that for every $p_-,p_+\in\F$ one can choose $q\in\Pzero$ with
\begin{equation}\label{merge}
       \norm{q(A')-\big(p_-(A)\oplus p_+(A)\big)}<\gamma .
\end{equation}
The integer $m$ defining $A'$ can be required to exceed any prescribed bound.
\end{prop}
\begin{proof}
Use Lemma~\ref{approx} with tolerance less than $h/2$ and small enough that
$\norm{p(B_\pm)-p(A)}<\gamma/3$ for every $p\in\F$. This is possible by
norm continuity of finitely many polynomials. For every ordered pair select
a polynomial $q$ by Lemma~\ref{separate} to within $\gamma/3$.

Identify the second copy of $K_L$ with $L^2(L,2L)$ by translation.
The direct sum $D=B_-\oplus B_+$ is compact and causal on the doubled interval, with
$W(D)\subset\Sigma_\omega$ by convexity. Apply Lemma~\ref{approx} again,
now to $D$, using its unrotated conclusion to get a single block $A'$ on the
whole interval. Take $\norm{A'-D}<h/2$ so small that
$\norm{q(A')-q(D)}<\gamma/3$ for all the already selected polynomials.
Lemma~\ref{approx} allows us to increase $m$
as needed at this last step. Writing $P(X,Y)=p_-(X)\oplus p_+(Y)$,
we obtain
\[
 \begin{aligned}
 \norm{q(A')-P(A,A)}
  &\le\norm{q(A')-q(D)}+\norm{q(D)-P(B_-,B_+)}\\
  &\quad+\max_{\sigma\in\{-,+\}}\norm{p_\sigma(B_\sigma)-p_\sigma(A)}<\gamma .
 \end{aligned}
\]
Also $\norm{A'-(A\oplus A)}\le\norm{A'-D}+\max_{\sigma\in\{-,+\}}\norm{B_\sigma-A}<h$.
\end{proof}

\noindent
The two approximations serve different purposes. The intermediate
operator $D$ leaves each half invariant, which allows separate choices of
polynomials. In the final operator $A'$ the fractional integral acts across
the midpoint. Only finitely many polynomial approximations have to
survive this last change, so there is no need for a uniform coefficient bound.

\section{How powers connect the two halves}\label{support}
Let $B=cJ^{1/m}+R$ be a block on $K_L$. Its $m$th power is especially
useful because $c^{-m}B^m$ differs from ordinary integration by a delayed
operator. We show that the delay cannot change the exponential rate of the
normalized moments of $J$, even for complex-valued functions.

\begin{lem}[Endpoint formula]\label{couple}
For nonzero $f,g\in K_L$, put $a=\inf\supp f$ and $b=\sup\supp g$,
using essential supports. If $a<b$, then
\[
 \limsup_{n\to\infty}
 \left((n-1)!\,c^{-mn}|\ip{B^{mn}f}{g}|\right)^{1/n}=b-a .
\]
In particular $\ip{B^{mn}f}{g}\ne0$ for some $n\ge1$.
\end{lem}

\begin{proof}
Put $d=b-a>0$. We first determine the growth of the moments for ordinary
integration. We then show that the contribution of all the terms involving
the delay has a strictly smaller exponential rate.

\topic{The scalar moments}
For the zero extensions of $f,g$ set
\[
 h(u)=\int_{\R}f(t)\overline{g(t+u)}\ud t
       =\big(f(-\cdot)*\overline g\big)(u).
\]
Both factors are compactly supported $L^1$ functions. The upper-endpoint
form of the Titchmarsh convolution theorem \cite{titch,ransford} gives
\[
           \sup\supp h=\sup\supp f(-\cdot)+\sup\supp\overline g=-a+b=d.
\]
In particular $\int_{d-\varepsilon}^d |h(u)|\ud u>0$ for every
$0<\varepsilon<d$. Thus restricting $h$ to $(0,d)$ preserves this
endpoint. By Fubini's theorem and the substitution $u=v-t$,
\[
 \begin{aligned}
  a_n:=(n-1)!\ip{J^nf}{g}
      &=\int_0^L\int_0^v(v-t)^{n-1}f(t)\overline{g(v)}\ud t\ud v\\
      &=\int_0^d u^{n-1}h(u)\ud u .
 \end{aligned}
\]
The bound $|a_n|\le d^{n-1}\norm h_{L^1}$ gives one half of
\begin{equation}\label{rate}
                         \limsup_{n\to\infty}|a_n|^{1/n}=d .
\end{equation}

\topic{Why complex cancellation cannot decrease the rate}
Suppose that $\limsup_n|a_n|^{1/n}<r<d$ for some $r>0$. Consider
the Cauchy transform
\[
         C(w)=\int_0^d\frac{h(u)}{w-u}\ud u
             =\sum_{n=1}^\infty\frac{a_n}{w^n}\qquad(|w|>d).
\]
The series follows by uniform expansion of the kernel on $[0,d]$.
By the root test it defines a holomorphic function on $|w|>r$.
The identity theorem applies separately in the upper and lower halves
of this region. Thus the integral on both sides of $(r,d)$ agrees with
the same holomorphic continuation across that interval. In particular,
for $r<v<d$,
\[
 \frac{C(v-i\varepsilon)-C(v+i\varepsilon)}{2\pi i}
 =\int_0^d\frac{\varepsilon\,h(u)}
                   {\pi((v-u)^2+\varepsilon^2)}\ud u .
\]
As $\varepsilon\downarrow0$, the left side tends to zero locally
uniformly. The right side is the Poisson integral of $h\mathbf1_{(0,d)}$
and tends to $h(v)$ at every Lebesgue point in $(r,d)$. Hence $h=0$
almost everywhere on $(r,d)$, contradicting its upper support endpoint.
This proves \eqref{rate}.

\topic{The kernel of the error}
Write $c^{-m}B^m=J+D$. The product containing only $cJ^{1/m}$ gives
$J$ after rescaling. Each of the other products contains $R$ and is
therefore of finite rank with delay at least $\delta$. The same holds
for $D$. Its Hilbert--Schmidt kernel $K(t,u)$ satisfies
\[
             K(t,u)=0\quad\text{for almost every }(t,u)
                         \text{ with }t-u<\delta .
\]
Indeed, for each rational $q\in(0,L)$ the operator from inputs supported
in $(q,L)$ to outputs restricted to $t<q+\delta$ is zero. By uniqueness
of the Hilbert--Schmidt kernel, $K$ vanishes almost everywhere on this
rectangle. The countable union of these rectangles covers the indicated
region, since $t-\delta<u$ allows a choice of $q$ strictly between
$\max(0,t-\delta)$ and $u$.

\topic{An exponential weight}
Let $M_sf(t)=e^{-st}f(t)$ for $s>0$. Write $J_s=M_sJM_s^{-1}$ and
$D_s=M_sDM_s^{-1}$. The kernel of $J_s$ is
$e^{-s(t-u)}\mathbf1_{\{u<t\}}$, so Young's inequality gives
$\norm{J_s}\le s^{-1}$. The support property of $K$ gives
\[
 \norm{D_s}\le\norm{D_s}_{\HS}
   =\left(\int_0^L\int_0^L e^{-2s(t-u)}|K(t,u)|^2\ud u\ud t\right)^{1/2}
   \le C_0e^{-s\delta},\qquad C_0=\norm D_{\HS}.
\]
Set $X_s=J_s+D_s$. The identity
$X_s^n-J_s^n=\sum_{j=0}^{n-1}X_s^{n-1-j}D_sJ_s^j$ keeps the factors
in their original order. Since $M_s$ is self-adjoint,
\[
 \begin{aligned}
 \big|\ip{\big((J+D)^n-J^n\big)f}{g}\big|
 &=\big|\ip{(X_s^n-J_s^n)M_sf}{M_s^{-1}g}\big|\\
 &\le e^{sd}\norm f\norm g\, nC_0e^{-s\delta}
                      (s^{-1}+C_0e^{-s\delta})^{n-1}.
 \end{aligned}
\]
Here $\norm{M_sf}\le e^{-sa}\norm f$ and $\norm{M_s^{-1}g}\le e^{sb}\norm g$.

\topic{Comparison of the two rates}
Let $b_n=(n-1)!\,c^{-mn}\ip{B^{mn}f}{g}$. We claim that
\begin{equation}\label{delayrate}
      \limsup_{n\to\infty}|b_n-a_n|^{1/n}
           \le \max\{d-\delta,0\}<d .
\end{equation}
If $d\le\delta$, every term in $(J+D)^n-J^n$ maps $f$ into
$K_L[a+\delta]$. Since $a+\delta\ge b$, each output is orthogonal to $g$,
including when the two support endpoints coincide. Thus $b_n=a_n$.

Suppose $d>\delta$ and put $\ell=d-\delta$. The exponential weight
in the error estimate is $e^{s(d-\delta)}=e^{s\ell}$. Taking $s=n/\ell$
and multiplying by $(n-1)!$ gives
\[
 |b_n-a_n|\le C_0\norm f\norm g\, n!\,e^n
 \left(\frac{\ell}{n}\right)^{n-1}
 \left(1+\frac n\ell C_0e^{-n\delta/\ell}\right)^{n-1}.
\]
The logarithm of the last factor is between zero and
$n(n-1)C_0e^{-n\delta/\ell}/\ell$, which tends to zero for the fixed block.
If $C_0>0$, taking $n$th roots and using Stirling's formula gives
\[
 \limsup_{n\to\infty}|b_n-a_n|^{1/n}
 \le e\lim_{n\to\infty}(n!)^{1/n}
                   \left(\frac{\ell}{n}\right)^{1-1/n}=\ell .
\]
If $C_0=0$, then $D=0$. This proves \eqref{delayrate} in all cases.

For a scalar sequence $u$ put $\mathcal R(u)=\limsup_n|u_n|^{1/n}$.
From $|u_n+v_n|\le2\max(|u_n|,|v_n|)$ we get
\[
 \mathcal R(\mathbf b)\le\max\{\mathcal R(\mathbf a),\mathcal R(\mathbf b-\mathbf a)\},\quad
 \mathcal R(\mathbf a)\le\max\{\mathcal R(\mathbf b),\mathcal R(\mathbf b-\mathbf a)\},
\]
where $\mathbf a=(a_n)$ and $\mathbf b=(b_n)$ are the moment sequences.
By \eqref{delayrate} and \eqref{rate},
$\mathcal R(\mathbf b-\mathbf a)<d=\mathcal R(\mathbf a)$, so
$\mathcal R(\mathbf b)=d$. In particular infinitely
many of the pairings are nonzero.
\end{proof}

\noindent
The case we shall use is $L=2\ell$ with $f$ nonzero on the first half and
$g$ nonzero on the second. Then $a<\ell<b$ regardless of the values of
$f$ and $g$ on their other halves.

\begin{corollarylocal}\label{tails}
Let $B$ be a block of order $1/m$ and $0\ne f\in K_L$. Put
$a=\inf\supp f$. For every $j_0\ge1$,
\[
       \overline{\operatorname{span}}\{B^{mj}f:j\ge j_0\}=K_L[a].
\]
The closed invariant subspaces of $B$ and of $B^m$ are exactly the
spaces $K_L[a]$, $0\le a\le L$.
\end{corollarylocal}
\begin{proof}
Causality gives one inclusion. Every nonzero $g\in K_L[a]$ satisfies
$\sup\supp g>a$ and hence detects infinitely many of these powers by
Lemma~\ref{couple}. This proves density. For a nonzero closed subspace
invariant under $B^m$, take the infimum $a$ of the left support endpoints
of its nonzero elements. The subspace contains $K_L[b]$ for each $b>a$.
Their union is dense in $K_L[a]$, which contains the subspace by definition.
Every $B$-invariant subspace is $B^m$-invariant, and each tail is
$B$-invariant.
\end{proof}

Thus every individual block has many invariant subspaces. The passage
to the limit will use the fact that a vector supported in the first
half is repeated on both halves at the next stage.

\Needspace{16\baselineskip}
\section{The inductive construction}\label{induct}
We work on an increasing family of intervals. We specify the inclusions
of their $L^2$ spaces, since the averaging argument depends on how a
vector at one stage is distributed over the later intervals.

\topic{The Hilbert space and the ampliations}
Let $H_n=K_{2^n}$, $n\ge0$. Identify $H_{n+1}$ with $H_n\oplus H_n$
by translation on the second half and embed $H_n$ isometrically by
$\iota_n x=2^{-1/2}(x,x)$. Write $\HH$ for the completion of the increasing
union and $P_n$ for orthogonal projection in $\HH$ onto $H_n$.
For $N\ge n$ the inclusion maps $x\in H_n$ to
\[
          M^{-1/2}(x,\ldots,x)\in H_N=H_n^{\oplus M},
             \qquad M=2^{N-n}.
\]
In particular $P_n\to I$ strongly. For $A\in\BH(H_n)$ define $\widehat A$
on $H_N$ by $A^{\oplus M}$. These prescriptions agree on overlaps because
$(X\oplus X)\iota_j=\iota_j X$ for $X\in\BH(H_j)$. Each restriction has
norm $\norm A$, so we have a bounded operator on $\HH$. The same argument
with $X^*$ gives $\widehat A^*=\widehat{A^*}$, hence $H_N$ reduces
$\widehat A$ for every $N\ge n$. The map $A\mapsto\widehat A$ is a unital
isometric $*$-homomorphism. Numerical range inclusions in $\Sigma_\omega$
pass to each direct sum by convexity, and then to $\HH$ by closedness.

\topic{Finite-dimensional subspaces}
Let $F_n\subset H_n$ consist of step functions on the uniform grid of mesh
$2^{-n}$. We have $\iota_n F_n\subset F_{n+1}$. For $N\ge n$, approximating
a vector of $H_n$ on the finer mesh $2^{-N}$ and repeating the approximation
with the factor $M^{-1/2}$ gives an element of $F_N$ with unchanged error.
Thus the union of the $F_n$ is dense in $\HH$. Write $E_n$ for the
orthogonal projection in $H_n$ onto $F_n$.
\begin{lem}[Finite tests]\label{tests}
For each block $A_n$ on $H_n$, $n\ge1$, there is a finite set
$\mathcal U_n\subset\Pzero$ with $\norm{p(A_n)}\le1$ for every
$p\in\mathcal U_n$ and a constant $\mu_n\in(0,1]$ such that
\[
       \max_{p\in\mathcal U_n}\real\ip{p(A_n)v}{w}\ge\mu_n
\]
for every pair $v=(v_-,v_+)$ and $w=(w_-,w_+)$ in $H_n$ satisfying
\begin{equation}\label{window}
 \norm v,\norm w\le2,\qquad
 \norm{E_{n-1}v_-},\ \norm{E_{n-1}w_+}\ge1/4 .
\end{equation}
\end{lem}
\begin{proof}
Let $\mathcal W_n$ be the set in \eqref{window}. The maps
$v\mapsto E_{n-1}v_-$ and $w\mapsto E_{n-1}w_+$ have finite rank,
so they take weak convergence to norm convergence. The two lower
bounds therefore determine a weakly closed subset of the weakly compact
product of balls of radius two.

Fix $(v,w)\in\mathcal W_n$. Since $v_-\ne0$ and $w_+\ne0$,
$\inf\supp v<2^{n-1}<\sup\supp w$. By Lemma~\ref{couple} there exists
$j\ge1$ with $\lambda=\ip{A_n^jv}{w}\ne0$. Set
\[
         p(z)=\frac{\overline\lambda}{|\lambda|}\,
                    \frac{z^j}{\norm{A_n^j}},\qquad K=p(A_n).
\]
Then $\norm K=1$ and $\real\ip{Kv}{w}=|\lambda|/\norm{A_n^j}>0$.
Since $j\ge1$, $K$ is compact. If $(v_i,w_i)$ tends weakly to $(v,w)$
in $\mathcal W_n$, then
\[
 |\ip{Kv_i}{w_i}-\ip{Kv}{w}|
 \le 2\norm{K(v_i-v)}+|\ip{Kv}{w_i-w}|\longrightarrow0 .
\]
Here compactness gives norm convergence of the first term on the bounded
ball. Thus the real pairing exceeds half its value at the chosen pair on
a relatively weakly open neighborhood. A finite subcover supplies
$\mathcal U_n$. Take $\mu_n$ to be the minimum of $1$ and the finitely
many positive thresholds.
\end{proof}

\Needspace{6\baselineskip}
\pdfbookmark[2]{Order of the inductive choices}{choices}
\topic{The order of the choices}
Given the data through stage $n-1$, proceed from left to right
\[
 \gamma_n \ \longrightarrow\ A_n
 \ \longrightarrow\ (\mathcal U_n,\mu_n)
 \ \longrightarrow\ \F_n
 \ \longrightarrow\ (k_n,\mathcal R_n)
 \ \longrightarrow\ \rho_n .
\]
The threshold $\mu_n$ first enters the choice of $\gamma_{n+1}$.
We choose $\rho_n$ last so that one perturbation bound controls every
polynomial in $\F_n$, one high power and the finite set $\mathcal R_n$
of radii used for scalar growth. The power exponent $k_n$ and the radii
can be chosen independently once $A_n$ is fixed.

Start with $A_0=0$ on $H_0$, $\F_0=\{0\}$ and $\rho_0=1$. Assume the
choices through stage $n-1$ have been made, and set
\[
       \gamma_n=2^{-n-4}\min\big(\{1\}\cup\{\mu_j:1\le j<n\}\big).
\]
Fix $j\ge1$. Since $\gamma_k\le2^{-k-4}\mu_j$ for $k>j$, the sum of
all later tolerances satisfies $\sum_{k>j}\gamma_k\le2^{-j-4}\mu_j$.

\topic{Choosing the block and its tests}
Use Proposition~\ref{step} with $A=A_{n-1}$, $h=\rho_{n-1}/2$,
$\gamma=\gamma_n$ and $\F=\F_{n-1}$. Take the integer $m_n$ in the
new block $A_n$ larger than $n$. Then $W(A_n)\subset\Sigma_\omega$ and
\[
                \norm{A_n-(A_{n-1}\oplus A_{n-1})}<\rho_{n-1}/2 .
\]
Apply Lemma~\ref{tests} to $A_n$ to obtain $\mathcal U_n$ and $\mu_n$.
For each ordered pair $(p_-,p_+)\in\F_{n-1}^2$ retain one polynomial
$q$ from \eqref{merge}. These polynomials together with
$\mathcal U_n$ and $0$ form $\F_n\subset\Pzero$.

Let $b_n=\max_{p\in\F_n}\norm{p(A_n)}$. Each retained polynomial has
norm at $A_n$ at most $b_{n-1}+\gamma_n$, since the norm of an orthogonal
direct sum is the maximum of the two norms. The new tests have norm at
most one. Hence
\[
 b_n\le\max\{1,b_{n-1}+\gamma_n\}
       \le1+\sum_{j=1}^n\gamma_j\le17/16<2 .
\]
This estimate is independent of the size of $\F_n$ and of the degrees
of the selected polynomials.

\subsection{One perturbation bound for a family of germs}\label{witness}
The next step explains how a countable construction can handle all germs
and all functionals. At stage $n$ set $X_n=\widehat A_n$ and consider
\[
\begin{split}
 \mathcal G_n&=\left\{h(w)=w+\sum_{k\ge2}a_k w^k:
                                  |a_k|\le n^k\ (k\ge2)\right\},\\
 \mathcal L_n&=\left\{\ell\in\BH(\HH)^*: \norm\ell\le1,\quad
                 \max_{1\le j\le n}|\ell(X_n^j)|\ge1/n\right\}.
\end{split}
\]
Give $\mathcal G_n$ the topology of coefficientwise convergence and
$\mathcal L_n$ the weak$^*$ topology. The first space is compact as a
product of closed disks. Its series converge uniformly on $|w|\le1/(2n)$
with a common summable majorant. The second is a closed subset of
the weak$^*$ compact dual ball. In particular the product with the
finite discrete set $\{1,\ldots,n\}$ is compact.

For each triple $(h,\ell,d)$ in this product choose $r>n$ by
Lemma~\ref{ray}, using $m_n>n$. The strict inequality
\begin{equation}\label{witnessineq}
       \left|\ell\big((I-r^d h(X)^d)^{-1}\big)\right|>\exp(r^n)
\end{equation}
holds at $X_n$ and persists in a product neighborhood of $X_n$
and the triple, with this fixed $r$. To see this, all operators close
enough to $X_n$ have spectrum inside $|w|<1/(2n)$ by upper
semicontinuity of the spectrum. On the bounding circle the resolvent
varies uniformly in norm. The integral
\[
       h(X)=\frac{1}{2\pi i}\int_{|w|=1/(2n)}
                         h(w)(wI-X)^{-1}\ud w
\]
therefore depends continuously on both variables. Inversion is continuous
on the open set of invertibles. Finally, evaluation $(\ell,Z)\mapsto\ell(Z)$
is jointly continuous here since
$|\ell'(Z')-\ell(Z)|\le\norm{Z'-Z}+|(\ell'-\ell)(Z)|$ on the dual ball.

Choose a finite subcover in the triple variables. Intersecting the
corresponding neighborhoods in the operator variable gives one
neighborhood of $X_n$ and a finite set $\mathcal R_n\subset(n,\infty)$.
For each $X$ in this neighborhood and each triple, at least one $r\in\mathcal R_n$
satisfies \eqref{witnessineq}. The choice may depend on the triple.
If $\mathcal L_n$ is empty the condition is vacuous.

\Needspace{9\baselineskip}
\topic{Choosing the radius last}
Choose $k_n\ge2$ so large that $\norm{A_n^{k_n}}<2^{-nk_n}$.
This is possible by quasinilpotence. Shrink the neighborhood above
and take $0<\rho_n<\rho_{n-1}/2$ so that the closed ball
$\norm{X-X_n}\le\rho_n$ lies in it and satisfies
\begin{equation}\label{safe}
 \norm{X^{k_n}}<2^{-nk_n},\qquad
 \max_{p\in\F_n}\norm{p(X)-p(X_n)}<2^{-n}.
\end{equation}
These remaining requirements involve finitely many norm-continuous
polynomial maps and are strict at $X_n$. This completes the induction.

\section{Passage to the limit}\label{passage}
\pdfbookmark[2]{Proof of Theorem B}{proofB}
\begin{proof}[Proof of Theorem~\ref{main}]
\topic{Convergence and spectrum}
The ampliations of $A_j$ and $A_j\oplus A_j$ coincide. By the choice
of $A_{j+1}$ we have $\norm{\widehat A_{j+1}-\widehat A_j}<\rho_j/2$.
Since $\rho_{j+1}<\rho_j/2$, the ampliations converge in norm to an
operator $T$ on $\HH$ satisfying
\[
 \norm{T-\widehat A_n}
 \le\frac12\sum_{j=n}^\infty\rho_j
 \le\frac{\rho_n}{2}\sum_{\ell=0}^\infty2^{-\ell}=\rho_n .
\]
Thus \eqref{safe} holds with $X=T$ at every stage. In particular,
$r(T)\le\norm{T^{k_n}}^{1/k_n}<2^{-n}$ for every $n\ge1$, whence
$\sigma(T)=\{0\}$. This use of the power estimates is essential because
we have taken a norm limit of different operators. Closedness of
$\Sigma_\omega$ gives $W(T)\subseteq\Sigma_\omega$.

\pdfbookmark[3]{The pairing estimate for transitivity}{boundB}
\topic{The estimate needed for transitivity}
We adapt the averaging argument of \href{https://arxiv.org/abs/2612.11974v1}{Badea, Lemma~2.3}.
For unit vectors $x,y\in\HH$, density of $\bigcup_jF_j$ gives
$n\ge1$ and $a,b\in F_{n-1}$ with $\norm{x-a},\norm{y-b}<1/8$. Then $7/8<\norm a,\norm b<9/8$.
Keep $n,a,b$ fixed. For each $N\ge n$ we will find $q_N\in\F_N$ such that
\begin{equation}\label{pairbound}
 \real\ip{q_N(T)x}{y}\ge
 \frac{7\mu_n}{16}-2\norm{(I-P_N)x}\norm{(I-P_N)y}-2^{-N}.
\end{equation}
The factor $7/16$ comes from an average of at least $\mu_n/2$ and
an approximation error of at most $\mu_n/16$. For this fixed $n$, the last two terms of \eqref{pairbound} tend to zero as $N\to\infty$,
since $P_N\to I$ strongly and $2^{-N}\to0$. The argument uses only
$\mu_n>0$, however small the later thresholds may be.

\topic{Finding enough pairs detected by the tests}
For $N\ge n$ write $M=2^{N-n}$ and $H_N=H_n^{\oplus M}$. In these
coordinates put
\[
 P_Nx=M^{-1/2}(v_j)_{j=1}^M,\qquad
 P_Ny=M^{-1/2}(w_j)_{j=1}^M .
\]
Keep $a,b$ in $F_{n-1}$ and write
$\widetilde a=\iota_{n-1}a=(a,a)/\sqrt2$,
$\widetilde b=\iota_{n-1}b=(b,b)/\sqrt2$ in $H_n$.
The embedding into $H_N$ repeats these vectors $M$ times with the
same factor $M^{-1/2}$. Hence
\[
 \frac1M\sum_{j=1}^M\norm{v_j-\widetilde a}^2=\norm{P_N(x-a)}^2<1/64,\qquad
 \frac1M\sum_{j=1}^M\norm{w_j-\widetilde b}^2<1/64 .
\]
Each index with $\norm{v_j-\widetilde a}\ge1/4$ contributes at least $1/16$ to
the first sum before division by $M$. There are fewer than $M/4$ such
indices, and the same count holds for the second sum. Thus the set
\[
 G_N=\{j:\norm{v_j-\widetilde a}<1/4,\ \norm{w_j-\widetilde b}<1/4\}
\]
has more than $M/2$ elements. For $j\in G_N$ both norms $\norm{v_j}$
and $\norm{w_j}$ are less than $9/8+1/4<2$. Moreover, since
$E_{n-1}a=a$ and $E_{n-1}b=b$, projection onto the required halves gives
\[
 \begin{aligned}
 \norm{E_{n-1}(v_j)_-}&\ge\norm a/\sqrt2-1/4>1/4,\\
 \norm{E_{n-1}(w_j)_+}&\ge\norm b/\sqrt2-1/4>1/4 .
 \end{aligned}
\]
These are precisely the two lower bounds in \eqref{window}.

For each $j\in G_N$ choose $p_j\in\mathcal U_n$ by Lemma~\ref{tests},
and elsewhere put $p_j=0$. The operator $C_N=\bigoplus_{j=1}^M p_j(A_n)$
has norm at most one and
\[
 \real\ip{C_NP_Nx}{P_Ny}
  =\frac1M\sum_{j=1}^M\real\ip{p_j(A_n)v_j}{w_j}
  \ge\frac{|G_N|}{M}\mu_n\ge\mu_n/2 .
\]

\pdfbookmark[3]{Combining the tests}{combineB}
\topic{From independent tests to one polynomial}
To approximate $C_N$ by one polynomial in $A_N$, put
$C_{n,j}=p_j(A_n)$ and $q_{n,j}=p_j$. For $n<k\le N$ and
$1\le j\le2^{N-k}$ set
\[
 C_{k,j}=C_{k-1,2j-1}\oplus C_{k-1,2j}.
\]
Let $q_{k,j}\in\F_k$ be the polynomial retained at stage $k$ for
$(q_{k-1,2j-1},q_{k-1,2j})$. Write
$e_k=\max_j\norm{q_{k,j}(A_k)-C_{k,j}}$.
By \eqref{merge} and the direct sum norm,
\[
 \norm{q_{k,j}(A_k)-C_{k,j}}
 \le\gamma_k+\max_{\ell\in\{2j-1,2j\}}
              \norm{q_{k-1,\ell}(A_{k-1})-C_{k-1,\ell}}
 \le\gamma_k+e_{k-1}.
\]
Thus $e_n=0$ and errors add only over the levels. Since $C_{N,1}=C_N$,
the polynomial $q_N=q_{N,1}$ belongs to $\F_N$ and satisfies
\[
 \norm{q_N(A_N)-C_N}\le\sum_{k=n+1}^N\gamma_k
 \le\mu_n\sum_{k>n}2^{-k-4}\le\mu_n/16 .
\]

\topic{Passing from $H_N$ to the whole space}
Set $Z_N=q_N(\widehat A_N)$ and $R_N=I-P_N$. The subspace $H_N$
reduces $Z_N$, so both mixed terms vanish in
\[
 \ip{Z_Nx}{y}=\ip{q_N(A_N)P_Nx}{P_Ny}+\ip{Z_NR_Nx}{R_Ny}.
\]
The first term has real part at least $\mu_n/2-\mu_n/16$. The second
has modulus at most $2\norm{R_Nx}\norm{R_Ny}$, since $\norm{Z_N}<2$.
Here $q_N$ varies with $N$, so norm convergence of the ampliations
alone would not justify replacing $Z_N$ by $q_N(T)$. The radius chosen
at level $N$ controls every polynomial in $\F_N$, including $q_N$.
The last bound in \eqref{safe} gives $\norm{q_N(T)-Z_N}<2^{-N}$.
Combining the three estimates yields
\[
 \real\ip{q_N(T)x}{y}
 \ge\left(\frac{\mu_n}{2}-\frac{\mu_n}{16}\right)
       -2\norm{R_Nx}\norm{R_Ny}-2^{-N},
\]
which proves \eqref{pairbound}. With $n$ fixed, take $N$ large enough
for the right side to be positive. If a nonzero proper closed invariant
subspace existed, we could take $x$ in it and $y$ in its orthogonal
complement. Then $\ip{q_N(T)x}{y}=0$ for all $N$, a contradiction.
In particular $T$ is transitive and $T\ne0$.

\topic{Normalization and scalar growth}
Write $b=\norm T>0$ and $Q=T/b$. This preserves transitivity and
the sector condition. We prove the following more precise form of
\eqref{growth}. Let $f(w)=f(0)+a w^d+O(w^{d+1})$ with $d\ge1$ and
$a\ne0$, and set $Y_f=(f(Q)-f(0)I)/a$. For every bounded complex-linear
functional $\ell$ on $\BH(\HH)$ detecting some positive power of $Q$,
and every $p>0$,
\begin{equation}\label{scalarfull}
 \limsup_{u\to+\infty}
 \frac{\log^+\left|\ell\big((I-uY_f)^{-1}\big)\right|}{u^p}=\infty .
\end{equation}
We can assume $\norm\ell=1$ since multiplication by a nonzero constant
does not affect the conclusion. If $\ell(Q^j)\ne0$ then
$\ell(X_n^j)\to b^j\ell(Q^j)\ne0$, so $\ell\in\mathcal L_n$ for all large $n$.

Take the holomorphic $d$th root with value one at zero of
$(f(w)-f(0))/(aw^d)$, after filling in the removable value. Multiplying
by $w$ gives a germ $h_0$ tangent to the identity with
$h_0^d=(f-f(0))/a$. Put $h(w)=b h_0(w/b)$. By Cauchy's estimates the
Taylor coefficients of $h$ grow at most geometrically, so $h\in\mathcal G_n$
for every sufficiently large $n$. Then $d\le n$ and $h(T)^d=b^dY_f$.
For each such $n$ choose $r_n\in\mathcal R_n$ as in \eqref{witnessineq}
with $X=T$. At $u_n=(br_n)^d$ the quotient in \eqref{scalarfull} is
greater than $b^{-dp}r_n^{n-dp}$, which tends to infinity since $r_n>n$.

\topic{Recovery of the algebra}
By quasinilpotence, every Taylor series of positive radius at zero
converges absolutely in norm at $Q$ and gives its holomorphic calculus
value. Thus $\mathcal A(f(Q))\subseteq\mathcal A(Q)$. Conversely,
a bounded functional vanishing on $\mathcal A(f(Q))$ kills $I$ and
all powers of $Y_f$. Since $Y_f$ is quasinilpotent, it kills
$(I-uY_f)^{-1}$ for every $u$ by the norm-convergent geometric series.
By \eqref{scalarfull} it must annihilate all positive powers of $Q$.
Hahn--Banach gives the reverse inclusion.

Finally $\ker Q=\{0\}$ by transitivity. For $x\ne0$ the vector $Qx$
is cyclic. Thus for $y\ne0$ some $j\ge1$ satisfies $\ip{Q^jx}{y}\ne0$.
Taking $\ell(Z)=\ip{Zx}{y}$ and $f(w)=w$ in \eqref{scalarfull} proves
\eqref{growth}. The same argument gives \eqref{scalarfull} for this
pair of vectors and every indicated germ.

\topic{Quasidiagonality}
Let $D_N=E_NP_N$ be the orthogonal projection of $\HH$ onto $F_N$,
with the inclusion into $\HH$ understood. While $P_N$ has infinite rank,
$D_N$ has finite rank.
These finite-rank projections increase strongly to $I$. Fix $n$ and
take $N\ge n$. Since $H_N$ reduces $\widehat A_n$ and $D_N$ vanishes
on $H_N^\perp$, their commutator is zero on $H_N^\perp$.
On $H_N$ the projection $D_N$ is the direct sum of $2^{N-n}$ copies of the
mesh-$2^{-N}$ grid projection $D_{N,n}$ on $H_n$. Hence
\[
 \norm{[D_N,\widehat A_n]}=\norm{[D_{N,n},A_n]}
 \le\norm{(I-D_{N,n})A_n}+\norm{(I-D_{N,n})A_n^*}.
\]
Both terms tend to zero as $N\to\infty$. Indeed, $D_{N,n}\to I$ strongly
on $H_n$ and convergence is uniform on the compact closures of the
images of its unit ball under $A_n$ and $A_n^*$. It follows that
\[
 \limsup_{N\to\infty}\norm{[D_N,T]}\le2\norm{T-\widehat A_n}.
\]
Now let $n\to\infty$. This proves quasidiagonality of $T$ and hence of
$Q$. Finally $\HH$ is separable and infinite-dimensional, so a unitary
identification with $H$ finishes the proof.
\end{proof}

\subsection{Accretivity and earlier constructions}\label{accretivity}
We compare the numerical range restriction with two other conditions
on transitive operators. P.~Tradacete
(\href{https://hexagonmath.org/2612.00658v1}{Hexagon 2612.00658v1})
constructed a transitive quasinilpotent contraction on $L^2[0,1]$ preserving
nonnegative functions. Here we require accretivity, i.e.,
$\real\ip{Qx}{x}\ge0$ for every $x\in H$.
Y.~Lin's \href{https://github.com/CoolRmal/transitive-operators/blob/26febf46b3c959a88b9100c82527cfddc3f694ee/Challenge.lean}{public statements}
announce arbitrary nonempty compact connected spectra for transitive
operators without a norm constraint.
Theorem~\ref{spectra} identifies the subsets of the unit circle that
occur as spectra of transitive contractions.

Foia\c{s}, Pearcy and Sz.-Nagy \cite[Section~4, Remark~(5)]{fps}
observed the reduction from accretive quasinilpotents to contractions
of spectral radius one by the Cayley transform. Conversely, given $C$
as in Theorem~\ref{contraction}, $I-C$ is accretive, quasinilpotent and
transitive. Kato's fractional power theorem \cite{kato} gives
$W((I-C)^{1/m})\subseteq\Sigma_{\pi/(2m)}$ for $m\ge2$.
Every invariant subspace of this root is invariant under its $m$th power.
Thus the angular conclusion alone follows from the singleton example.
Our construction enforces the sector constraint at each step and
simultaneously gives \eqref{growth}.

For comparison, Atzmon's theorem \cite[Corollary~8 and Remark~1]{atz},
applied to $iQ$, yields a nontrivial hyperinvariant subspace for a nonzero
accretive quasinilpotent $Q$ if, for some $M,c,\epsilon>0$,
\[
       \norm{(\lambda I-Q)^{-1}}\le M\exp(c/|\lambda|)
       \qquad (0<|\lambda|<\epsilon).
\]
Indeed, $\operatorname{Im}\ip{iQx}{x}=\real\ip{Qx}{x}\ge0$ and
$\norm{(zI-iQ)^{-1}}=\norm{((-iz)I-Q)^{-1}}$.
For $\lambda=1/r>0$, the left side of the displayed inequality equals
$r\norm{(I-rQ)^{-1}}$.
Condition \eqref{growth} rules out such a bound on the positive axis
even with $c/|\lambda|$ replaced by $c/|\lambda|^p$ for any fixed $p>0$.

\subsection{The trace obstruction under similarity}\label{trace}
The Cayley transform of a quasinilpotent $N$ always has spectrum $\{1\}$.
For Badea's \href{https://arxiv.org/abs/2612.11974v1}{matrix construction (Section~3.e)}, a faithful trace
prevents this transform from being contractive when $N\ne0$.

In the norm closure of a nested union of full matrix algebras with unital
ampliations, the normalized traces agree and define a faithful tracial
state $\varphi$. Indeed the quotient map by any proper closed ideal is
isometric on every matrix stage and hence on the closure. The trace kernel
$\{X:\varphi(X^*X)=0\}$ is a proper closed two-sided ideal and must be zero.
If $N$ is a quasinilpotent norm limit of nilpotents in these stages, then
$\varphi(N^j)=0$ for all $j\ge1$. Accretivity would imply
$\real N=(N+N^*)/2=0$ by faithfulness, and then $N=0$ by normality.

\begin{prop}\label{traceprop}
Let $\mathcal A$ be a unital $C^*$-algebra with a faithful tracial state
$\varphi$. If $X\in\mathcal A$ is power bounded and
$\varphi(X^k)=1$ for every $k\ge1$, then $X=I$.
\end{prop}
\begin{proof}
Represent $\mathcal A$ by left multiplication on $L^2(\mathcal A,\varphi)$,
the completion for $\ip{X}{Y}=\varphi(Y^*X)$. This representation is
faithful since $\varphi$ is faithful. Let $\xi$ denote the vector $I$
and let $\mathcal M$ be the generated von Neumann algebra. The vector
state $Z\mapsto\ip{Z\xi}{\xi}$ extends $\varphi$. It is tracial on
$\mathcal M$ by weak operator density, applying separate weak continuity
of multiplication first in one variable and then in the other.

To check faithfulness, right multiplication by $Y\in\mathcal A$ is
bounded since
$\varphi(Y^*X^*XY)=\varphi(XYY^*X^*)\le\norm Y^2\varphi(X^*X)$.
These right multiplications commute with $\mathcal M$ and their values
at $\xi$ form a dense set. Thus $Z\xi=0$ for $Z\in\mathcal M$ implies
$Z=0$. We continue to denote this faithful trace by $\varphi$.

By power boundedness and the mean ergodic theorem,
\[
       \frac1n\sum_{k=1}^n X^k \longrightarrow P
       \quad\text{strongly},\qquad
       P^2=P,\quad \operatorname{ran}P=\ker(I-X).
\]
Thus $P\in\mathcal M$ and $\varphi(P)=1$ by the vector state formula.
The idempotent $P$ need not be orthogonal. Let $F$ be the orthogonal
projection onto its range. Then $F\in\mathcal M$ as the support
projection of $PP^*$. Since $FP=P$ and $PF=F$,
$\varphi(F)=\varphi(PF)=\varphi(FP)=1$. Faithfulness applied to $I-F$
gives $F=I$, so $\ker(I-X)$ is the whole space.
\end{proof}

\topic{Traces of quasinilpotents}
Let $N$ be quasinilpotent in a unital $C^*$-algebra and let $\psi$ be
any tracial state. For $\varepsilon>0$, the spectral radius formula gives
norm convergence of
\[
 H_\varepsilon=\sum_{j=0}^\infty\varepsilon^{-2j}(N^*)^jN^j\ge I,
 \qquad N^*H_\varepsilon N=\varepsilon^2(H_\varepsilon-I).
\]
Set $S=H_\varepsilon^{1/2}$. Then
$(SNS^{-1})^*(SNS^{-1})=\varepsilon^2(I-H_\varepsilon^{-1})$.
Hence $|\psi(N)|=|\psi(SNS^{-1})|\le\varepsilon$, so $\psi(N)=0$.
Applying the argument to $N^j$ gives $\psi(N^j)=0$ for every $j\ge1$.

Suppose now that $\psi$ is faithful and $f$ is holomorphic near zero
with $f(0)=1$. The Taylor series of $f^k$ converges in norm at $N$,
so $\psi(f(N)^k)=1$ for all $k\ge1$. If, in a faithful representation,
$f(N)=V^{-1}CV$ with $\norm C\le1$, then
$\norm{f(N)^k}\le\norm{V^{-1}}\norm V$. By
Proposition~\ref{traceprop}, $f(N)=I$. Thus for $N\ne0$ neither $I-N$
nor $(I-N)(I+N)^{-1}$ is similar to a contraction.

\begin{prop}\label{unique}
If $N$ is a bounded accretive quasinilpotent on a Hilbert space,
$C^*(I,N)$ has exactly one tracial state. It is the character taking
$N$ to zero.
\end{prop}
\begin{proof}
Choose unit vectors $x_k$ with $Nx_k\to0$. Otherwise $N$ would be
bounded below by some $c>0$, giving $r(N)\ge c$. Put $D=\real N\ge0$.
Since $\norm{Dx_k}^2\le\norm D\ip{Dx_k}{x_k}\to0$, also
$N^*x_k=(2D-N)x_k\to0$. Every nonempty word in $N,N^*$ thus tends
to zero on these vectors. For each $*$-polynomial $P$ we obtain
$|P(0,0)|\le\norm{P(N,N^*)}$. Evaluation at zero is well defined
and extends to a character.

For a tracial state $\psi$, the preceding similarity argument gives
$\psi(N)=0$ and hence $\psi(D)=0$. The set
$\{Z:\psi(Z^*Z)=0\}$ is a closed two-sided ideal by traciality and
Cauchy--Schwarz. In the quotient the induced trace is faithful, so
the image of $D$ vanishes. The image of $N$ is then skew-adjoint
and quasinilpotent, hence zero. The quotient is generated by the
identity alone, which forces $\psi$ to be the character just constructed.
\end{proof}

\subsection{Lower bounds for the norms of powers}\label{decay}
Badea (\href{https://arxiv.org/abs/2612.11974v1}{Theorem~A(d)}) allows arbitrarily fast decay along a
subsequence in the matrix construction. By Badea, Calderaro, Noor and Viana Reis (\href{https://arxiv.org/abs/2612.15738v1}{arXiv:2612.15738v1, Theorem~B}), if
a transitive $X$ satisfies $\liminf_{d\to\infty}d^2\norm{X^d}^{1/d}=0$,
then $t\mapsto\ip{e^{-tX}x}{y}$ is unbounded on $[0,\infty)$ whenever
$x,y\ne0$. Accretivity precludes this behavior. In fact, every bounded
accretive operator $X$ satisfies
\begin{equation}\label{powerbd}
  \norm{X^d}^{1/d}\ge\frac{(d!)^{1/d}}{4(d-1)^2}\norm X
                    \ge\frac{\norm X}{4ed}\qquad(d=2,3,\ldots).
\end{equation}
Differentiating $\norm{e^{-tX}x}^2$ gives $\norm{e^{-tX}}\le1$ for
$t\ge0$. For $P_{d-1}(t)=\sum_{j=0}^{d-1}(-tX)^j/j!$, Taylor's formula gives
\[
 \norm{e^{-tX}-P_{d-1}(t)}
 \le\frac{\norm{X^d}}{(d-1)!}\int_0^t(t-s)^{d-1}\ud s
 =\frac{t^d\norm{X^d}}{d!}.
\]
If $X^d=0$, the polynomial is bounded on the half-line and hence constant,
giving $X=0$.
Otherwise set $R=(d!/\norm{X^d})^{1/d}$. Then $\norm{P_{d-1}(t)}\le2$
on $[0,R]$. For unit vectors $x,y$, apply Markov's inequality
(\href{https://arxiv.org/abs/2612.15738v1}{Lemma~4.7 therein}) to $\ip{P_{d-1}(t)x}{y}$ on this interval.
The change of variable from $[-1,1]$ contributes a factor $2/R$. Hence
$\norm X=\norm{P'_{d-1}(0)}\le(2/R)(d-1)^2\cdot2$.
Substitute $R$ and use $d!\ge(d/e)^d$ to get \eqref{powerbd}.

In particular, $d^2\norm{X^d}^{1/d}\to\infty$ for each nonzero
accretive $X$. For the limit $T$ in Theorem~\ref{main} before normalization,
\eqref{safe} and \eqref{powerbd} imply $k_n>2^n\norm T/(4e)$.
This is consistent with Section~\ref{induct}, since for each fixed $n$
we can take $k_n$ arbitrarily large.

The numerical range also bounds the rate of decay in a fixed sector.
The exponent below is optimal even among the transitive examples.

\begin{prop}\label{sharp}
Let $0<\omega<\pi/2$ and $\beta=2\omega/\pi$. If
$W(X)\subseteq\Sigma_\omega$, then for every integer $d\ge2$,
\[
             \norm{X^d}^{1/d}\ge \frac{\norm X}{32e^2}d^{-\beta}.
\]
For the class $\mathcal Q_\omega$ of all operators satisfying
Theorem~\ref{main} with this angle,
$\inf_{Q\in\mathcal Q_\omega}\norm{Q^d}^{1/d}\asymp_\omega d^{-\beta}$.
\end{prop}
\begin{proof}
Set $\theta=\pi/2-\omega$ and $a=1+\beta$.
Suppose $p$ has degree at most $d$ and $|p|\le1$ for $|z|\le1$,
$|\arg z|\le\theta$. Lagrange interpolation at $j/d$, $0\le j\le d$,
gives, for $|z|\le1$,
\[
 |p(z)|\le\sum_{j=0}^{d}\frac{2^d d^d}{j!(d-j)!}
          =\frac{4^d d^d}{d!}\le(4e)^d .
\]
In the complementary sector $0<\arg(e^{-i\theta}z)<a\pi$, put
$w=(e^{-i\theta}z)^{1/a}$ with this choice of argument. The sector
inside the disk becomes the upper half-disk. The harmonic function
\[
             H(w)=\frac2\pi\arg\frac{1+w}{1-w}
\]
has boundary values zero on the open diameter and one on the open
semicircle. Subharmonic comparison gives
$\log|p(z)|\le d\log(4e)H(w)$ there. At the two corners the upper
limit of $\log|p|$ is at most zero by continuity and $H\ge0$.
For $|w|\le1/2$ the logarithmic series gives
$H(w)\le4|w|/(\pi(1-|w|^2))\le2|w|$.
On $|z|=(2d)^{-a}$ we thus have $|p(z)|\le4e$ in both sectors.
Cauchy's estimate yields $|p'(0)|\le4e(2d)^a$.

For $|\arg z|\le\theta$, accretivity of $zX$ gives $\norm{e^{-zX}}\le1$.
If $X^d=0$, \eqref{powerbd} gives $X=0$. Otherwise take
$R=(d!/\norm{X^d})^{1/d}$. The same integral remainder along the ray
through $z$ bounds the Taylor polynomial of degree $d-1$ of $e^{-RzX}$
by two on the truncated sector. Apply the preceding estimate to its
matrix coefficients between unit vectors, divided by two. This gives
$R\norm X\le8e(2d)^a\le32e d^{1+\beta}$. Since $(d!)^{1/d}\ge d/e$,
the lower bound follows.

For the upper bound start Section~\ref{induct} with $A_0=J^\beta$ on
$K_1$, $\F_0=\{0\}$ and any $\rho_0>0$. Proposition~\ref{step} requires
only compactness, causality and the sector inclusion at this first step,
all verified in Section~\ref{block}. The tests start at $n=1$. Thus
$\norm{T-\widehat A_0}\le\rho_0$, and as $\rho_0\downarrow0$ the
normalized limits approach $\widehat A_0/\norm{A_0}$ in norm.
For each fixed $d$, continuity and the fractional integral estimate give
\[
 \inf_{Q\in\mathcal Q_\omega}\norm{Q^d}^{1/d}
 \le \frac{1}{\norm{J^\beta}\,\Gamma(1+d\beta)^{1/d}}
 \le C_\omega d^{-\beta}
\]
by Stirling's formula. The approximating example may depend on $d$.
\end{proof}

\section{Local inversion and the Ritt estimate}\label{apps}
Theorem~\ref{main} includes germs with vanishing derivative. For a
locally invertible germ there is a shorter argument which works for
every quasinilpotent. We record it to separate the part of the calculus
needed in Section~\ref{evolution} from the stronger conclusions of
Section~\ref{passage}.

\begin{lem}\label{local}
If $\sigma(Q)=\{0\}$ and $f$ is holomorphic near $0$ with $f'(0)\ne0$,
then $\Lat(f(Q))=\Lat(Q)$.
\end{lem}
\begin{proof}
Write $f(z)=\sum_{j\ge0}a_jz^j$ near zero. Choose $\rho>0$ so that
$f$ is holomorphic on a neighborhood of $|z|\le\rho$, and let
$M=\max_{|z|=\rho}|f(z)|$. Cauchy's estimate gives $|a_j|\le M\rho^{-j}$.
Since $\norm{Q^j}^{1/j}\to0$, we have $\norm{Q^j}\le(\rho/2)^j$ for all
large $j$. Consequently the Taylor series converges absolutely in operator
norm at $Q$, even if $\norm Q>\rho$. It represents $f(Q)$ by the
holomorphic calculus, using uniform convergence on a smaller circle around
zero. Every closed $Q$-invariant subspace is therefore invariant under $f(Q)$.

For the reverse inclusion, let $g$ be the holomorphic local inverse at
$f(0)$, which exists since $f'(0)\ne0$. By spectral mapping,
$\sigma(f(Q))=\{f(0)\}$. Applying the preceding argument to
$z\mapsto g(f(0)+z)$ and the quasinilpotent $f(Q)-f(0)I$ shows that
$g(f(Q))$ is a norm limit of polynomials in $f(Q)$. The composition rule
gives $g(f(Q))=Q$, since $g\circ f$ agrees with the identity near
$\sigma(Q)$. This proves the reverse inclusion.
\end{proof}

\topic{Powers of the contraction in Theorem~\ref{contraction}}
For every integer $k\ge1$ the function $f(z)=(1+z)^k$ satisfies
$f'(0)=k$. Applying Lemma~\ref{local} to $C-I$ gives
\[
                 \Lat(C^k)=\Lat(C-I)=\Lat(C).
\]
Thus all positive powers of $C$ are transitive. In Section~\ref{transition}
we replace the singleton by an arc to prescribe the first power for
which transitivity fails.

\topic{Recovering the angular bound from the singleton spectrum}
We give a direct verification of the fractional power observation in
Section~\ref{accretivity} for this case. Take any contraction $C$ as in
Theorem~\ref{contraction}. Let $m\ge2$, $\alpha=\pi/(2m)$ and
$u(z)=(1-z)^{1/m}$ with the principal branch and $u(1)=0$. Then $u$ is
continuous on $\overline\D$, holomorphic on $\D$ and takes values in
$\Sigma_\alpha$. Uniform polynomial approximation on $\overline\D$
and von Neumann's inequality define $U=u(C)$, with $U^m=I-C$.

For either sign put $v=e^{\pm i(\pi/2-\alpha)}u$. Since $\real v\ge0$,
the function $(1-v)/(1+v)$ lies in the disk algebra and has modulus at
most one. Its value at $C$ is a contraction. Thus
$\norm{(I-v(C))x}\le\norm{(I+v(C))x}$ for every $x$. The norm identity
\eqref{cayleyidentity} with $v(C)$ in place of $Q$ gives
$\real\ip{v(C)x}{x}\ge0$. Taking both signs
gives $W(U)\subseteq\Sigma_\alpha$. Finally $\sigma(U)=\{0\}$ by
spectral mapping for $U^m$, and every $U$-invariant subspace is invariant
under $C=I-U^m$. This explains the angular conclusion. The growth
estimate \eqref{growth} uses the additional choices in Section~\ref{witness}.

\subsection{The Ritt estimate}\label{ritt}
For an operator $T$ with spectrum in $\overline\D$ put
\[
             K(T)=\sup_{|z|>1}|z-1|\,\norm{(zI-T)^{-1}}.
\]
The Ritt condition is $K(T)<\infty$. Lyubich \cite{lyu} constructed
operators with this property and spectrum $\{1\}$ using fractional
integration, including examples of infinite resolvent order. We estimate
$K(T)$ within the class of transitive contractions.

\begin{prop}\label{rittprop}
Let $Q$ be as in Theorem~\ref{main}. For $s>0$ the operator
$C_s=(I-sQ)(I+sQ)^{-1}$ is a transitive quasidiagonal contraction
with $\sigma(C_s)=\{1\}$ and
\begin{equation}\label{rittbd}
                 1<K(C_s)\le (1+s)\sec\omega .
\end{equation}
The finite values of $K(T)$ over transitive contractions with spectrum
$\{1\}$ are exactly the numbers in $(1,\infty)$.
\end{prop}
\begin{proof}
The proof of Theorem~\ref{contraction} in Section~\ref{generators} applies to $sQ$. For $|z|>1$,
put $w=(z+1)/(z-1)$. Then $\real w=(|z|^2-1)/|z-1|^2>0$ and
\[
 \begin{aligned}
 (zI-C_s)(I+sQ)&=(z-1)I+(z+1)sQ,\\
 (z-1)(zI-C_s)^{-1}&=(I+sQ)(I+wsQ)^{-1}.
 \end{aligned}
\]
The angle between $-1$ and each nonzero point of $ws\Sigma_\omega$
is at least $\pi/2-\omega$. Thus for every unit vector $x$,
\[
 \norm{(I+wsQ)x}\ge |1+ws\ip{Qx}{x}|
       \ge\operatorname{dist}(-1,ws\Sigma_\omega)\ge\cos\omega .
\]
Since $I+wsQ$ is invertible by quasinilpotence, its inverse has norm
at most $\sec\omega$. The upper bound follows from $\norm{I+sQ}\le1+s$.

For any contraction $T$ set $F(u)=(1-u)(I-uT)^{-1}$ on $\D$.
The substitution $u=1/z$ gives $\sup_{u\in\D}\norm{F(u)}=K(T)$.
In particular $K(T)\ge1$ since $F(0)=I$. If equality holds, the analytic
function $\ip{F(u)x}{x}$ for each unit vector $x$ has modulus at most one
and takes the value one at zero. It is constant by the maximum principle.
Polarization gives $F(u)=I$, whence $0=F'(0)=T-I$. Such an operator
cannot be transitive.

To obtain every larger value, fix $Q$ and put $G_s(w)=(I+wsQ)^{-1}$.
The map $z\mapsto w$ above covers the open right half-plane except
for $1$, which can be included in the supremum by continuity. Thus
\[
 K(C_s)=\sup_{\real w>0}\norm{(I+sQ)G_s(w)},\qquad
 \partial_sG_s(w)=-s^{-1}G_s(w)(I-G_s(w)).
\]
Since $\norm{G_s(w)}\le\sec\omega$, these functions of $s$ are locally
Lipschitz on $(0,\infty)$ uniformly in $w$, as is the supremum.
Letting $w\downarrow0$ gives $K(C_s)\ge\norm{I+sQ}\ge s-1$.
For any target $k>1$ choose $\omega$ with $\sec\omega<k$, take
$Q$ from Theorem~\ref{main} and start with $s$ small enough that
$(1+s)\sec\omega<k$. Continuity gives some $s$ with $K(C_s)=k$.
\end{proof}

\section{Mittag--Leffler solution families}\label{evolution}
We prove Corollary~\ref{app}. For every $t>0$ and $\alpha>0$ the
function $f(z)=E_\alpha(-t^\alpha z)$ has $f(0)=1$ and
$f'(0)=-t^\alpha/\Gamma(1+\alpha)\ne0$. Lemma~\ref{local} and spectral
mapping give transitivity and spectrum $\{1\}$. Thus a contraction
estimate always gives equality in norm. The proof of strong stability
depends on the order.

\subsection{Orders up to one}
For $\alpha=1$, accretivity gives
\[
 \frac{\mathrm d}{\mathrm dt}\norm{e^{-tQ}v}^2
           =-2\real\ip{Qe^{-tQ}v}{e^{-tQ}v}\le0.
\]
For $0<\alpha<1$, the Mainardi probability density $M_\alpha$ satisfies
$\int_0^\infty s^k M_\alpha(s)\ud s=k!/\Gamma(1+\alpha k)$
\cite[Eq.~(4.5)]{mw}. We claim that
\begin{equation}\label{subordination}
 S_\alpha(t)=\int_0^\infty M_\alpha(s)e^{-s t^\alpha Q}\ud s .
\end{equation}
Indeed, expanding the exponential is justified in operator norm since
\[
 \sum_{k\ge0}\frac{(t^\alpha\norm Q)^k}{k!}
       \int_0^\infty s^k M_\alpha(s)\ud s
 =\sum_{k\ge0}\frac{(t^\alpha\norm Q)^k}{\Gamma(1+\alpha k)}
 =E_\alpha(t^\alpha\norm Q)<\infty .
\]
Termwise integration gives the defining series for $S_\alpha(t)$.
The integral is an average of contractions against a positive density
of mass one, so $\norm{S_\alpha(t)}\le1$. In both cases the spectral
value $1$ gives the reverse inequality.

\topic{Strong stability}
For $|\theta|\le\pi/2-\omega$ the operator $e^{i\theta}Q$ is accretive.
Applying the derivative estimate above along each such ray gives
$\norm{e^{-zQ}}\le1$ throughout this sector. The distance from $t>0$ to
its boundary is $t\cos\omega$. Cauchy's estimate on the circle of half
this radius about $t$ gives
\[
                  \norm{Qe^{-tQ}}\le\frac{2}{t\cos\omega}.
\]
Transitivity and $Q\ne0$ imply $\ker Q=\{0\}$ and
$\overline{\operatorname{ran}Q}=H$ since both subspaces are $Q$-invariant.
Thus $\overline{\operatorname{ran}Q^*}=(\ker Q)^\perp=H$ as well.
For $x,y\in H$ we have
$\norm{e^{-tQ}x}\le\norm{x-Qy}+2\norm y/(t\cos\omega)$.
Let $t\to\infty$ and use density of the range. The adjoint estimate
gives the same conclusion for $e^{-tQ^*}$.

For $0<\alpha<1$ and each $s>0$, $st^\alpha\to\infty$ as $t\to\infty$.
In \eqref{subordination} and its adjoint the integrands applied to $x$
are bounded in norm by $M_\alpha(s)\norm x$. Dominated convergence
therefore gives $S_\alpha(t)x\to0$ and $S_\alpha(t)^*x\to0$.
The norm of each operator remains one.

\subsection{Orders above one and the angular endpoint}
Let $1<\alpha\le2-2\omega/\pi$. We use a positive definite extension,
a method related to dilation arguments for Volterra equations
\cite{sv}. The endpoint requires an estimate at frequency zero.
Define $V(t)=S_\alpha(t)$ for $t\ge0$ and $V(-t)=V(t)^*$ for $t>0$.

\topic{Positive definiteness and contractivity}
For $\real\lambda>0$ use principal powers. The Laplace transform is
\[
 F(\lambda)=\int_0^\infty e^{-\lambda t}S_\alpha(t)\ud t
    =\lambda^{\alpha-1}(\lambda^\alpha I+Q)^{-1}
    =(\lambda I+\lambda^{1-\alpha}Q)^{-1}.
\]
Indeed, termwise integration in norm is justified by convergence of
$\sum_{k\ge0}\norm{Q^k}(\real\lambda)^{-1-\alpha k}$, by
quasinilpotence. Since $\omega+(\alpha-1)\pi/2\le\pi/2$,
$\lambda^{1-\alpha}Q$ is accretive. Inversion preserves accretivity
for invertible operators, as follows by testing the inverse on $By$
when the operator is $B$. Hence $\real F(\lambda)\ge0$.

For $\epsilon>0$ the Fourier transform, with kernel $e^{-it\xi}$ and
no prefactor, of $e^{-\epsilon|t|}V(t)$ is
\[
 D_\epsilon(\xi)=F(\epsilon+i\xi)+F(\epsilon+i\xi)^*\ge0.
\]
It is norm integrable. Indeed, expanding the inverse for large $|\xi|$
gives $D_\epsilon(\xi)=2\epsilon I/(\epsilon^2+\xi^2)+O(|\xi|^{-1-\alpha})$
uniformly for $0<\epsilon\le1$, and for fixed $\epsilon$ the remaining
interval is compact. Norm Fourier inversion at $t$ and at zero yields
\begin{equation}\label{density}
 e^{-\epsilon|t|}V(t)=\int_\R e^{it\xi}\ud P_\epsilon(\xi),\qquad
 \ud P_\epsilon(\xi)=D_\epsilon(\xi)\frac{\ud\xi}{2\pi},\qquad
 P_\epsilon(\R)=I .
\end{equation}
For finitely many $t_j\in\R$ and $x_j\in H$, integrate the squared norm
of $\sum_j e^{it_j\xi}D_\epsilon(\xi)^{1/2}x_j$ against $\ud\xi/(2\pi)$
and let $\epsilon\downarrow0$. This gives
$\sum_{j,k}\ip{V(t_j-t_k)x_j}{x_k}\ge0$.
The two-point inequality implies $\norm{V(t)}\le1$ since $V(0)=I$.

\topic{Strong stability}
Fix $\delta>0$. On $|\xi|>\delta$, $D_\epsilon$ converges in
$L^1$ in operator norm to $D_0(\xi)=F(i\xi)+F(i\xi)^*$.
Here the formula for $F$ extends continuously to each nonzero point
of the imaginary axis since $\sigma(Q)=\{0\}$. The integrable tail
estimate is uniform. The Fourier integral of this truncated limit
tends to zero in norm as $|t|\to\infty$ by the Riemann--Lebesgue lemma.

For $J_\delta=[-\delta,\delta]$ we claim that
\[
 \left\|\int_{J_\delta} e^{it\xi}\ud P_\epsilon(\xi)x\right\|^2
 \le\ip{P_\epsilon(J_\delta)x}{x}
 \le 2\delta\real\ip{F(\delta+\epsilon)x}{x}.
\]
The first inequality follows by testing against a unit vector and
applying Cauchy--Schwarz to the positive density in \eqref{density}.
For the second, use
$\mathbf1_{J_\delta}\le2\delta^2/(\delta^2+\xi^2)$ and
integrate \eqref{density} against $\delta e^{-\delta t}$ on $t\ge0$.
Taking real parts gives the integral of $\delta^2/(\delta^2+\xi^2)$
against the positive scalar measure.

Now $\delta F(\delta)=\delta^\alpha(\delta^\alpha I+Q)^{-1}$ is
contractive by accretivity. Applied to $Qy$ it has norm at most
$2\delta^\alpha\norm y$, by the resolvent identity. Since $Q$ has dense
range, $\delta F(\delta)\to0$ strongly as $\delta\downarrow0$.
In \eqref{density} let $\epsilon\downarrow0$ at fixed $t$, then let
$|t|\to\infty$ at fixed $\delta$. The resulting upper bound for
$\limsup_{|t|\to\infty}\norm{V(t)x}^2$ is
$2\delta\real\ip{F(\delta)x}{x}$, which tends to zero. This proves both
strong limits, including the endpoint, and completes the proof of
Corollary~\ref{app}.

\topic{Necessity for positive definiteness}
For $1<\alpha<2$ the angular restriction on $W(Q)$ is necessary
for positive definiteness of this extension. Indeed, if $V$ is positive
definite, integration of the kernel gives, for $\real\lambda>0$,
\[
 0\le\int_0^\infty\!\int_0^\infty
 e^{-\lambda t-\overline\lambda s}\ip{V(t-s)x}{x}\ud s\ud t
   =\frac{\real\ip{F(\lambda)x}{x}}{\real\lambda}.
\]
This follows by approximating on compact squares by Riemann sums and
splitting at $s=t$, using $\norm{V(t)}\le1$ for the tails.
Hence $F(\lambda)^{-1}$ is accretive. Put $\lambda=re^{i\theta}$,
multiply by $r^{\alpha-1}$ and let $r\downarrow0$. Both limiting
rotations $e^{\pm i(\alpha-1)\pi/2}Q$ are accretive by letting
$\theta\to\mp\pi/2$, so $W(Q)\subseteq\Sigma_{(2-\alpha)\pi/2}$.
This argument uses the full positive definiteness assumption.

\subsection{The initial value problem and the obstruction at order two}
For $0<\alpha<2$, $\alpha\ne1$, put $m=\lceil\alpha\rceil$.
In the time variable let $J^\gamma$ act on $H$-valued functions.
The Caputo problem
\[
 J^{m-\alpha}u^{(m)}=-Qu,\qquad
 u(0)=x,\qquad u'(0)=0\quad\text{if }m=2
\]
has the unique solution $u(t)=S_\alpha(t)x$ among functions with
$m-1$ continuous derivatives and locally absolutely continuous
$(m-1)$st derivative. To see this, differentiate the defining series.
For $b>0$ the sum of the $L^1(0,b)$ norms of the $m$th derivatives
is bounded by
\[
     \sum_{k\ge1}\frac{b^{\alpha k-m+1}\norm{Q^kx}}
                        {\Gamma(2+\alpha k-m)}<\infty .
\]
When $m=2$, the first derivatives of the nonconstant terms vanish at
zero. At each fixed $t>0$ the beta integral gives
\[
 J^{m-\alpha}\left(\frac{t^{\alpha k-m}}{\Gamma(1+\alpha k-m)}\right)
 =\frac{t^{\alpha(k-1)}}{\Gamma(1+\alpha(k-1))}.
\]
The sum after multiplication by $\norm{Q^kx}$ is bounded by
$\norm Q E_\alpha(t^\alpha\norm Q)\norm x$. This justifies integration
term by term and the index shift giving $-Qu$. Applying $J^\alpha$ to
the difference of two solutions gives $v=-QJ^\alpha v$ almost everywhere,
hence everywhere by continuity. Iteration on $[0,b]$ yields
$\norm v_\infty\le\norm Q^n b^{n\alpha}\norm v_\infty/\Gamma(1+n\alpha)$,
so $v=0$.

\begin{prop}\label{order2}
If $X$ is bounded and quasinilpotent, $\alpha\ge2$ and
$M=\sup_{t\ge0}\norm{E_\alpha(-t^\alpha X)}<\infty$, then $X=0$.
\end{prop}
\begin{proof}
For $\eta>0$ take $C_\eta$ with $\norm{X^k}\le C_\eta\eta^k$.
Truncate $E_\alpha(-uX)$ at degree $n-1$ on
$0\le u\le R_n=n^2/(4e^2\eta)$. Since
$\Gamma(1+\alpha k)\ge(2k)!\ge(2k/e)^{2k}$ for $k\ge1$, the tail
is bounded by $C_\eta\sum_{k\ge n}16^{-k}$. For large $n$ the polynomial
has norm at most $M+1$. Applying Markov's inequality on $[0,R_n]$
to its scalar matrix coefficients at zero gives
\[
 \frac{\norm X}{\Gamma(1+\alpha)}
 \le\frac{2(n-1)^2(M+1)}{R_n}\le8e^2\eta(M+1).
\]
Let $\eta\downarrow0$. In particular a fixed nonzero $Q$ cannot give
contractions along a sequence of orders tending to two, since the defining
series converges locally uniformly in the order near two for each $t$.
\end{proof}

\section{Spectra on the unit circle}\label{arcs}
We prove Theorem~\ref{spectra} in two steps. First we use the singleton
spectrum of $C$ to control all spectral values of a bounded analytic
function of $C$. We then deform the arc obtained in this way by a
conformal map continuous on the closed disk.

\subsection{From a point to an arc}
The contraction $C$ in Theorem~\ref{contraction} is completely nonunitary.
Indeed, a nonzero reducing subspace on which $C$ is unitary would have
to be $H$ by transitivity. A unitary with spectrum $\{1\}$ equals $I$.
We use the contractive unital $H^\infty(\D)$ functional calculus for
completely nonunitary contractions \cite[Theorem~III.2.1]{nagy}.
The point of using this calculus here is that the function which produces
the arc need not extend continuously to $1$.

For $g\in H^\infty(\D)$ let $\operatorname{Cl}(g,1)$ denote the set of
limits of $g(z_j)$ along sequences $z_j\in\D$ tending to $1$.
Since $g$ is bounded, $\operatorname{Cl}(g,1)$ is a nonempty compact
set, the intersection of the nested compact sets
$\overline{g(\D\cap\{|z-1|<1/j\})}$ for $j\ge1$. For a compact set
$K\subset\C$ its polynomial hull is
\[
 \widehat K=\{\lambda\in\C:|p(\lambda)|\le\max_K|p|
                         \text{ for every }p\in\C[z]\}.
\]

\begin{lem}\label{peak}
If $C$ is a completely nonunitary contraction with $\sigma(C)=\{1\}$,
then $\sigma(g(C))\subseteq\widehat{\operatorname{Cl}(g,1)}$ for all
$g\in H^\infty(\D)$.
\end{lem}
\begin{proof}
Put $b(z)=(1+z)/2$, $T=g(C)$ and $K=\operatorname{Cl}(g,1)$.
Fix a polynomial $p$. The role of $b$ is to suppress the values of
$p\circ g$ away from $1$ without changing the spectrum of $p(T)$.

Indeed, for each $n\ge1$, $Y_n=b(C)^n-I$ is quasinilpotent by polynomial
spectral mapping. It commutes with $X=p(T)$ because both operators lie
in the image of the same commutative algebra. Thus
$\norm{(XY_n)^j}^{1/j}\le\norm X\,\norm{Y_n^j}^{1/j}\to0$.
If $\lambda I-X$ is invertible, the factorization
\[
 \lambda I-X-XY_n=(\lambda I-X)\big(I-(\lambda I-X)^{-1}XY_n\big)
\]
has an invertible second factor, since $(\lambda I-X)^{-1}$ commutes
with the quasinilpotent $XY_n$. The reverse implication follows by
the same argument with $X+XY_n$ and the perturbation $-XY_n$.
Hence $\sigma(p(T)b(C)^n)=\sigma(p(T))$. For $\lambda\in\sigma(T)$,
polynomial spectral mapping and contractivity of the calculus give
\[
 |p(\lambda)|\le r(p(T))=r\big(p(T)b(C)^n\big)
 \le\norm{p(T)b(C)^n}
 \le\sup_{z\in\D}|p(g(z))|\,|b(z)|^n .
\]

Given $\epsilon>0$, choose a small open disk $U$ about $1$ such that
$|p(g(z))|\le\max_K|p|+\epsilon$ on $U\cap\D$. Otherwise there would
be a sequence $z_j\to1$ violating this bound, and boundedness of $g$
would give a convergent subsequence of values with limit in $K$, a
contradiction. Since $|b|$ attains one on $\overline\D$ only at $1$,
$\rho=\max_{\overline\D\setminus U}|b|<1$. Splitting the supremum gives
\[
      |p(\lambda)|\le\max\{\max_K|p|+\epsilon,\,
                                    \rho^n\norm{p\circ g}_\infty\}.
\]
Let $n\to\infty$ and then $\epsilon\downarrow0$. This proves
$\lambda\in\widehat K$.
\end{proof}

\noindent
The extended spectral mapping theorem \cite[Theorem~(a) and (3.2)]{fm}
and the corona theorem \cite{carleson} even give the inclusion in the
cluster set itself. Indeed a representing character with coordinate
value $1$ is a limit of point evaluations in $\D$. For a proper arc,
the elementary estimate above suffices.

\pdfbookmark[3]{Proof of Theorem D(i)}{proofDi}
\begin{proof}[Proof of Theorem~\ref{spectra}\textup{(i)}]
A separation of the spectrum into two disjoint nonempty compact sets
would give a Riesz projection different from $0$ and $I$. Its range would
be a nontrivial closed invariant subspace, so the spectrum is connected.
The full circle is excluded by \cite[Corollary~1.2]{bcp}. Cutting $\T$ at
a missing point identifies the spectrum with a compact interval, possibly
a point. Conversely $\zeta C$ realizes the singleton $\{\zeta\}$ for
every $\zeta\in\T$.

For a nondegenerate arc, rotation reduces the problem to
$E=\{e^{is}:|s|\le a\}$, $0<a<\pi$. The operator $C$ belongs to
class \textup{(P)} of \cite{fps}, since it is a completely nonunitary
contraction with connected spectrum containing $1$.

Apply the theorem of Foia\c{s}, Pearcy and Sz.-Nagy \cite[p.~274]{fps}
with $\epsilon=2a$. Assertions~(1) and~(3) give a conformal map $g$
of $\D$ into itself for which
\[
        \sigma(g(C))\cap\T=E,\qquad \Lat(g(C))=\Lat(C).
\]
In particular $g(C)$ is transitive and it is a contraction by the
$H^\infty$ calculus. To identify its \emph{entire} spectrum we use another
property of the map constructed in that proof. Property~(b) on
p.~277 of \cite{fps} gives $\operatorname{Cl}(g,1)=E$.
The complement of a proper closed arc in $\C$ is connected, so
$\widehat E=E$. Indeed, for $\lambda\notin E$, Runge's theorem
approximates $(z-\lambda)^{-1}$ uniformly on $E$ by polynomials $p_j$.
Then $1-(z-\lambda)p_j(z)$ equals one at $\lambda$ and tends to zero
uniformly on $E$. Applying Lemma~\ref{peak} gives
\[
                 E\subseteq\sigma(g(C))\subseteq\widehat E=E .
\]
This last inclusion excludes all interior spectral points.
\end{proof}

\topic{Domination of a proper arc}
Foia\c{s}, Pearcy and Sz.-Nagy \cite[p.~274]{fps} also asked whether
domination of a proper subarc forces a nontrivial invariant subspace.
Here a second application of the same conformal map is needed, since
$\sigma(g(C))\cap\D$ is empty. Set $U=(g\circ g)(C)$. Assertions~(2)
and~(3) of their theorem give $\Lat(U)=\Lat(C)$ and show that almost
every $\zeta\in E$ (for arc length) is a nontangential limit of points
of $\sigma(U)\cap\D$. In other words, for almost every such $\zeta$
one can find $z_j\in\sigma(U)\cap\D$ tending to $\zeta$ with
$\sup_j|\zeta-z_j|/(1-|z_j|)<\infty$. This is domination of the arc.
The composition is bounded by one on $\D$, so $U$ is still a contraction.
Rotation gives the counterexample for any nondegenerate proper closed arc.

\subsection{Conformal images of an arc}\label{transfer}
Write $A(\D)$ for the disk algebra of functions continuous on
$\overline{\D}$ and holomorphic in $\D$. For a contraction $T$, the von
Neumann inequality extends polynomial evaluation to a contractive
unital homomorphism $f\mapsto f(T)$ on $A(\D)$.

\begin{lem}\label{jordan}
Let $\Omega$ be a bounded Jordan domain and let $f$ map $\D$ conformally
onto $\Omega$. Use its homeomorphic extension to the closures.
For every contraction $T$ we have
\[
             \sigma(f(T))=f(\sigma(T)),\qquad
             \Lat(f(T))=\Lat(T).
\]
For every entire function $h$,
$\norm{h(f(T))}\le\max_{w\in\overline\Omega}|h(w)|$.
\end{lem}
\begin{proof}
Carath\'eodory's theorem gives the indicated extension.
Choose polynomials $p_j$ converging to $f$ uniformly on $\overline\D$.
By von Neumann's inequality $p_j(T)\to f(T)$ in norm.

\topic{Spectral mapping}
Here the approximants commute with their limit. To see why this suffices,
let $X,Y$ commute and take $\lambda\in\sigma(X)\setminus\sigma(Y)$.
Factor
\[
      \lambda I-X=(\lambda I-Y)
           \big(I-(\lambda I-Y)^{-1}(X-Y)\big).
\]
The second factor is singular, so $1$ belongs to the spectrum of
$(\lambda I-Y)^{-1}(X-Y)$. Since the factors in this product commute,
\[
 1\le r\big((\lambda I-Y)^{-1}(X-Y)\big)
 \le r\big((\lambda I-Y)^{-1}\big)r(X-Y)
 \le\frac{\norm{X-Y}}{\operatorname{dist}(\lambda,\sigma(Y))}.
\]
The middle inequality follows by taking $n$th roots of norms of powers.
Interchanging $X,Y$ gives the Hausdorff distance bound
$d_H(\sigma(X),\sigma(Y))\le\norm{X-Y}$. Thus
\[
 \begin{aligned}
 d_H\big(\sigma(f(T)),f(\sigma(T))\big)
 &\le\norm{f(T)-p_j(T)}
       +d_H\big(p_j(\sigma(T)),f(\sigma(T))\big)\\
 &\le\norm{f(T)-p_j(T)}+\max_{\overline\D}|p_j-f|\longrightarrow0 ,
 \end{aligned}
\]
where we used spectral mapping for polynomials.

\topic{Recovering the operator}
By the first approximation, $\Lat(T)\subseteq\Lat(f(T))$. The inverse
$f^{-1}$ is continuous on $\overline\Omega$ and holomorphic in $\Omega$.
Since $\overline\Omega$ has connected complement, Mergelyan's theorem
gives polynomials $q_j$ converging to $f^{-1}$ uniformly there.
Applying the contractive calculus to $T$ gives
\[
 \norm{q_j(f(T))-T}\le\max_{\overline\D}|q_j\circ f-\mathrm{id}|
            =\max_{\overline\Omega}|q_j-f^{-1}|\longrightarrow0 .
\]
This proves the opposite lattice inclusion even when $\norm{f(T)}>1$.
For an entire $h$, its series converges uniformly on $\overline\Omega$
and in norm at $f(T)$. Consequently $h(f(T))=(h\circ f)(T)$, whose
norm is at most $\max_{\overline\Omega}|h|$.
\end{proof}

\pdfbookmark[3]{Proof of Theorem D(ii)}{proofDii}
\begin{proof}[Proof of Theorem~\ref{spectra}\textup{(ii)}]
Necessity follows from compactness, $r(T)=1$ and
\cite[Corollary~1.2]{bcp}. Conversely, given a nonempty compact
$K\subsetneq\T$, put
\[
 \rho(\zeta)=1-\tfrac14\operatorname{dist}(\zeta,K),\qquad
 \Omega=\{r\zeta:\zeta\in\T,\ 0\le r<\rho(\zeta)\}.
\]
The function $\rho$ is continuous and $1/2\le\rho\le1$, since the
diameter of $\T$ is two. The polar curve $\zeta\mapsto\rho(\zeta)\zeta$
is injective because its values have distinct arguments at distinct
points. It bounds the Jordan domain $\Omega$. Each radius meets the
boundary at exactly one point, and $\rho(\zeta)=1$ precisely on $K$.
It follows that $\overline\Omega\cap\T=K$.

Let $f$ map $\D$ conformally onto $\Omega$ and extend it to the closures.
Some point of $\partial\Omega$ lies inside $\D$, since $K\ne\T$.
Hence $f^{-1}(K)$ is a proper compact subset of $\T$. Remove a small
open arc whose closure lies in its complement. The remainder $E$ is a
nondegenerate proper closed arc containing $f^{-1}(K)$.
By part~\textup{(i)} choose a transitive contraction $T$ with
$\sigma(T)=E$. By Lemma~\ref{jordan}, $R=f(T)$ is transitive,
$\sigma(R)=f(E)$ and $\norm R\le\max_{w\in\overline{\Omega}}|w|=1$.
Since
$K\subseteq f(E)\subseteq\overline\Omega$, we get $\sigma(R)\cap\T=K$
and $r(R)=\norm R=1$.
\end{proof}

\noindent
For example, take a Cantor set of positive arc length contained in
a proper arc of $\T$. The spectrum $f(E)$ is itself a Jordan arc, yet its
intersection with $\T$ is totally disconnected and has positive length.

\subsection{Strong stability of the realizations}\label{stable}
Here and in Section~\ref{transition} we use the specific maps in
\cite[pp.~276--277]{fps}. For a nondegenerate proper closed arc $E$
write $g_E$ for the corresponding map, with a rotation of its values
if needed. By property (a) on p.~277, it has a continuous extension to
$\overline\D\setminus\{1\}$ taking values in $\D$.
In particular $g_E(\D\setminus U)$ has compact closure inside $\D$
for each neighborhood $U$ of $1$.

\begin{lem}\label{damp}
Let $C$ be the contraction of Theorem~\ref{contraction}. Suppose
$b_j\in H^\infty(\D)$ are uniformly bounded and tend uniformly to zero
on $\D\setminus U$ for every neighborhood $U$ of $1$. Then $b_j(C)$
and $b_j(C)^*$ tend strongly to zero. The assertion holds for nets as well.
\end{lem}
\begin{proof}
Splitting the supremum into $U$ and its complement gives
\[
 \norm{b_j(C)(I-C)}
    \le\sup_{z\in\D}|b_j(z)(1-z)|\longrightarrow0 .
\]
The same norm bound applies to $b_j(C)^*(I-C^*)$ by commutation.
Both $I-C$ and $I-C^*$ have dense range because transitivity excludes
eigenvectors of $C$ and $C^*$. Uniform boundedness gives both limits.
\end{proof}

To complete Theorem~\ref{spectra}, take $b_k=g_E^k$ in part (i).
For a singleton $\{\zeta\}$ use $\zeta(I+C)/2$, applying the lemma
to $b_k(z)=(\zeta(1+z)/2)^k$. This affine map preserves the invariant
subspaces. In part (ii) take $b_k=(f\circ g_E)^k$, since $f(\D)\subset\D$.
The composition agrees with $f(g_E(C))$ before taking powers by
uniform polynomial approximation of $f$ on $\overline\D$. In all cases
the required decay off $U$ follows by compactness.

\Needspace{14\baselineskip}
\subsection{Approaching each boundary point from inside the disk}
There is another realization of Theorem~\ref{spectra}\textup{(ii)}
in which even isolated points of $K$ are approached almost radially.

\begin{prop}\label{radial}
For every nonempty compact $K\subsetneq\T$ there is a transitive
contraction $R$ with $\sigma(R)\cap\T=K$ such that
\[
 \sup_{\zeta\in K}\operatorname{dist}\big((1-s)\zeta,\sigma(R)\cap\D\big)
                          =O(s^2)\qquad(s\downarrow0).
\]
\end{prop}
\begin{proof}
We first record the radial information in the construction of
\cite[pp.~276--277]{fps}. Let $E$ be a nondegenerate proper closed arc
and $F$ a closed subarc of its relative interior. Take a transitive
contraction $T$ whose spectrum is a proper closed arc with $1$ in its
relative interior, using part~\textup{(i)}. It is completely nonunitary,
since a unitary operator on $H$ has a nontrivial invariant subspace.
In particular $T$ belongs to class \textup{(P)}. The same theorem of
\cite[p.~274]{fps} gives $U=g_E(T)$ transitive with $\sigma(U)\cap\T=E$.

Let $r_j$ be the inner radii of the successive removed annular sectors
$L_j$ in \cite[p.~276, Fig.~1]{fps}, rotating the picture for $E$.
The formulas there give $1-r_j\asymp j^{-1}$ and
$r_{j+1}-r_j=O(j^{-2})$. The angular intervals of the circular edges
exhaust the interior of $E$, so the boundary path inside $\D$ contains
$r_j F$ for all large $j$. The boundary preimages of these edges under
$g_E$ tend uniformly to $1$ on $F$. Indeed, otherwise a sequence of
points of $r_j F$ approaching a point of $F$ would contradict
property (c) on p.~277 of \cite{fps}. Thus the preimages belong to
$\sigma(T)$ eventually and are continuity points by property (a).
Proposition (FM) on p.~273 of \cite{fps} now gives $r_j F\subseteq\sigma(U)$.

Choose a smooth $0\le\chi\le1/2$ on $\T$ vanishing precisely on $K$.
One may sum a countable family of nonnegative smooth bumps supported
off $K$ whose positive sets cover $\T\setminus K$, scaling the $j$th
summand to have $C^j$ norm below $2^{-j-1}$ for $j\ge1$. Use the
domain in part~\textup{(ii)} with $\rho=1-\chi$ and a conformal map
$f\colon\D\to\Omega$. The radial graph is a smooth regular Jordan curve.
By the Kellogg--Warschawski theorem \cite[Theorem~3.6]{pom}, both
$f$ and $f^{-1}$ have bounded derivatives up to the boundary.

Choose $F$ and $E$ as above with $f^{-1}(K)$ in the relative interior
of $F$. Lemma~\ref{jordan} gives a transitive contraction $R=f(U)$
with $\sigma(R)\cap\T=K$. For $\zeta\in K$, let $z=f^{-1}((1-s)\zeta)$.
Uniformly for small $s$, $z/|z|\in F$ and $1-|z|\le Cs$ by integrating
the inverse derivative along the radius ending at $\zeta$. Take
$r_j\le |z|\le r_{j+1}$. Then
\[
 0\le |z|-r_j\le r_{j+1}-r_j
       \le C'(1-r_{j+1})^2\le C'C^2s^2 .
\]
The point $f(r_j z/|z|)$ is in $\sigma(R)\cap\D$ and the derivative
bound for $f$ gives the claimed distance.
\end{proof}

\section{A prescribed transition time}\label{transition}
The right side of a rectangle prescribes the generator spectrum. Its height
fixes the transition time and its position ensures contractivity.

\pdfbookmark[2]{Proof of Theorem E}{proofE}
\begin{proof}[Proof of Theorem~\ref{time}]
Let
\[
  \Omega=\{w\in\C:-1<\real w<0,\ |\operatorname{Im} w|<\pi/\tau\},
  \qquad J=i[-\pi/\tau,\pi/\tau].
\]
For a conformal map $f$ of $\D$ onto $\Omega$, the boundary extension
gives a proper closed arc $E=f^{-1}(J)$ of $\T$.

Take $T=g_E(C)$ as in the proof of Theorem~\ref{spectra}\textup{(i)}
and put $A=f(T)$. In particular $\sigma(T)=E$.

Lemma~\ref{jordan} gives $\Lat(A)=\Triv$, $\sigma(A)=J$ and
\[
           \norm{e^{tA}}\le\max_{w\in\overline\Omega}|e^{tw}|=1
           \qquad(t\ge0).
\]
The norm bound uses the whole rectangle. Its right side alone gives
the spectrum by the holomorphic spectral mapping theorem,
\[
          \sigma(S(t))=\exp(tJ)=\{e^{is}:|s|\le\pi t/\tau\}.
\]
Since $A$ is bounded, $S(t)=e^{tA}$ is uniformly continuous and has
inverse $e^{-tA}$. Moreover $A$ commutes with each $S(t)$. A closed
hyperinvariant subspace of $S(t)$ is therefore invariant under $A$ and
must be trivial. This argument applies on both sides of the transition.

\topic{Stability}
Write $b_t(z)=\exp(tf(g_E(z)))$. Then $S(t)=b_t(C)$ by polynomial
approximation of $f$ and the exponential series. Off any neighborhood
of $1$, the image under $g_E$ has compact closure inside $\D$, on which
$\real f$ has strictly negative maximum. Thus $b_t\to0$ uniformly there
and $\norm{b_t}_\infty\le1$. Lemma~\ref{damp} gives both strong limits.

\topic{Before the transition}
For $0<t<\tau$ put $h_t(z)=\exp(tf(z))$. If $h_t(z_1)=h_t(z_2)$ for
$z_1,z_2\in\overline\D$, then
\[
 t\big(f(z_1)-f(z_2)\big)\in 2\pi i\mathbb Z,\qquad
 t\big|\operatorname{Im}(f(z_1)-f(z_2))\big|\le 2\pi t/\tau<2\pi.
\]
Thus $f(z_1)=f(z_2)$, so $z_1=z_2$. It follows that $h_t$ maps $\D$
conformally onto a Jordan domain and extends homeomorphically to the
closures. By the disk algebra calculus $h_t(T)=e^{tf(T)}=S(t)$.
Applying Lemma~\ref{jordan} to $h_t$ now gives
$\Lat(S(t))=\Lat(h_t(T))=\Lat(T)=\Triv$.

\Needspace{6\baselineskip}
\pdfbookmark[3]{The bilateral chain}{chainE}
\topic{At and after the transition}
At $t=\tau$ the endpoints of $J$ have the same exponential image.
The preceding inverse argument ceases to apply. To establish the existence
of invariant subspaces, fix $t\ge\tau$ and put $B=S(t)$. The interval
$[-\pi t/\tau,\pi t/\tau]$ contains $[-\pi,\pi]$, so $\sigma(B)=\T$.
Brown, Chevreau and Pearcy \cite[Corollary~1.2]{bcp} give a nontrivial
invariant subspace. For the chain we use their stronger result
\cite[Theorem~1.1]{bcp}. Since $B$ has no nontrivial closed hyperinvariant
subspace, that theorem places $B$ in the class $\mathbb A_1(r)$ for some $r$.

Let $\mathcal A_B$ be the weak$^*$-closed unital algebra generated by $B$.
We use two properties of this class \cite[pp.~30--31]{bcp}.
The functional calculus $\Phi_B\colon H^\infty(\D)\to\mathcal A_B$
is an isometric weak$^*$ homeomorphism, and every weak$^*$-continuous linear functional
on $\mathcal A_B$ has the form $X\mapsto\ip{Xx}{y}$.
Evaluation at zero on $H^\infty(\D)$ is weak$^*$ continuous, being
integration of boundary values against normalized arc length. Thus
$\Lambda(\Phi_B(u))=u(0)$ defines a weak$^*$-continuous functional on
$\mathcal A_B$. There exist $x,y\in H$ such that
\[
         \ip{p(B)x}{y}=\Lambda(p(B))=p(0)\qquad(p\in\C[z]).
\]
Taking $p=1$ gives $\ip{x}{y}=1$, whereas $p(z)=z^n$ gives
$\ip{B^nx}{y}=0$ for every $n\ge1$. Let
\[
 M_t=\overline{\operatorname{span}}\{B^nx:n\ge0\},\qquad
 BM_t=\overline{\operatorname{span}}\{B^nx:n\ge1\}.
\]
The second equality holds since $B$ is a bounded isomorphism of $H$
onto itself. Thus $M_t$ is $B$-invariant, $BM_t$ is closed and
$y\perp BM_t$. In particular $x\notin BM_t$. The sum $\C x+BM_t$
is closed as the sum of a finite-dimensional space and a closed subspace.
It contains the orbit of $x$ and is contained in $M_t$. Consequently
\[
                       M_t=\C x\oplus BM_t
\]
as a topological direct sum. In particular $M_t\ne\{0\}$, and surjectivity
excludes $M_t=H$, which would imply $BM_t=M_t$. For every
$j\in\mathbb Z$, $B^j$ is a bounded isomorphism commuting with $B$.
Hence $B^jM_t$ is again closed, nonzero, proper and $B$-invariant, and
\[
             B^jM_t=\C B^jx\oplus B^{j+1}M_t .
\]
Each successive quotient therefore has dimension one.
The argument selects $x$ and $y$ for the individual operator $B=S(t)$,
so the subspace $M_t$ may depend on $t$.
\end{proof}

\subsection{The invariant lattice after the transition}\label{lattice}
For an operator $B$, write $\mathcal W(B)$ for the weak-operator closed
unital algebra it generates. It is reflexive if it consists exactly of
the operators preserving every member of $\Lat(B)$.

\begin{prop}\label{rich}
For the semigroup constructed above, $\mathcal W(S(t))$ is reflexive
exactly when $t\ge\tau$ among positive times. At every such time the
successive quotients in Theorem~\ref{time} can have any prescribed
positive finite dimension or countably infinite Hilbert dimension.
In the latter case the invariant lattice contains an interval isomorphic
to the full closed-subspace lattice of $\ell^2$.
\end{prop}
\begin{proof}
For $0<t<\tau$ the reflexive hull is $\BH(H)$ by transitivity, whereas
$\mathcal W(S(t))$ is commutative. Fix $t\ge\tau$ and put $B=S(t)$.
By the preceding proof, $\Phi_B$ is an isometric weak$^*$ homeomorphism
onto $\mathcal A_B$ and every weak$^*$-continuous functional on
$\mathcal A_B$ is a vector functional. This last condition is property
$(A_1)$ in \cite{exner}.

We check the $C_{00}$ condition on the representation used there.
Let $u_j$ be a bounded weak$^*$-null net in $H^\infty(\D)$.
It tends uniformly to zero on compact subsets of $\D$, by continuity of
point evaluations and the Cauchy estimates. Write $B=b_t(C)$ as in the
proof of Theorem~\ref{time}. Since $b_t(\D\setminus U)$ is relatively
compact in $\D$, Lemma~\ref{damp} applied to $u_j\circ b_t$ gives
\[
 \Phi_B(u_j)=(u_j\circ b_t)(C)\longrightarrow0
       \quad\text{strongly, and likewise for the adjoints}.
\]
For the composition identity one can approximate each fixed $u$ by its
bounded Fej\'er polynomials. On bounded sets pointwise convergence to an
analytic limit implies weak$^*$ convergence, by convergence of Taylor
coefficients and density of trigonometric polynomials in $L^1(\T)$.
This applies also after composition with $b_t$. Both calculi are
weak$^*$ continuous. The representation is therefore of type $C_{00}$.

Exner, Jo and Jung \cite[Theorem~2.4 and Corollary~2.9]{exner} give
reflexivity and property $(A_{\aleph_0})$. The latter supplies
simultaneous vector representations for countable arrays of weak$^*$-
continuous functionals. For an index set $J$ of the desired cardinality,
apply this to the array $\delta_{ij}\operatorname{ev}_0\circ\Phi_B^{-1}$.
There are vectors $x_i,y_j$ with
\[
             \ip{p(B)x_i}{y_j}=\delta_{ij}p(0)
                       \qquad(i,j\in J,\ p\in\C[z]).
\]
Let $M=\overline{\operatorname{span}}\{B^nx_i:n\ge0,\ i\in J\}$.
Then $BM$ is closed and all $y_j$ annihilate it. The cosets of $x_i$
are linearly independent and have dense span in $M/BM$, so its
Hilbert dimension is $|J|$. In particular $M\ne0$ and $M\ne H$, since
$B$ is onto. Invertibility transports this quotient along the bilateral
chain. Every closed subspace $N$ with $BM\subseteq N\subseteq M$
satisfies $BN\subseteq BM\subseteq N$. For infinite $J$, taking
quotients by $BM$ identifies this interval with the closed subspaces of
a separable infinite-dimensional Hilbert space.
\end{proof}

\Needspace{12\baselineskip}
\subsection{The first power with a nontrivial invariant subspace}
\begin{prop}\label{powers}
For every integer $m\ge2$ there is an invertible contraction $V$ such
that, for each positive integer $k$,
\[
     \Lat(V^k)=\Triv\quad\Longleftrightarrow\quad 1\le k<m .
\]
For $k\ge m$, $\sigma(V^k)=\T$ and $\Lat(V^k)$ contains a strictly
decreasing bilateral chain with successive quotients of dimension one. For every $k\ge1$,
$V^k$ has only trivial closed hyperinvariant subspaces.
\end{prop}
\begin{proof}
Set $\tau=m$ in Theorem~\ref{time} and take $V=S(1)$. Then $V^k=S(k)$
for each $k\ge1$.
\end{proof}

Before the first turn around the circle one can also recover $V$ from
$V^k$ by the principal $k$th root. Indeed, $|\arg z|\le\pi/m<\pi/k$
on $\sigma(V)$, so this root of $z^k$ equals $z$ near $\sigma(V)$.
Runge approximation on a compact annular sector around $\sigma(V^k)$
avoiding the negative real axis gives norm-polynomial recovery by the
contour calculus.

\topic{The square and higher powers}
Once a transitive member of class \textup{(P)} is available, the
proof of \cite[Corollary~2]{fps} already yields a transitive contraction
whose square has a nontrivial invariant subspace. To see this, start with
$C$ from Theorem~\ref{contraction} and take the map $h=g\circ g$ of
Foia\c{s}, Pearcy and Sz.-Nagy for the semicircle
$E=\{e^{is}:|s|\le\pi/2\}$. Then $h(C)$ is transitive and
$\sigma(h(C))\cap\D$ dominates $E$. Thus almost every point of $E$
belongs to the closed set $\sigma(h(C))$, which therefore contains $E$.
Polynomial spectral mapping gives
\[
              \sigma(h(C)^2)\supseteq \{\zeta^2:\zeta\in E\}=\T .
\]
The conclusion follows from \cite[Corollary~1.2]{bcp}. The modification
in \cite[Section~4, Remark~(1)]{fps} also makes $h(C)$ invertible.
Foia\c{s} and Pearcy \cite[Theorem~2.1 and Corollary~2.5]{fp} give a
stronger description of the enlarged lattice of the square.

J.~Sendall (\href{https://hexagonmath.org/2612.00726v1}{Hexagon 2612.00726v1, Theorem~2.1}) constructs a transitive quasinilpotent
whose $m$th power has nontrivial reducing subspaces. Lin
(\href{https://github.com/CoolRmal/transitive-operators/blob/26febf46b3c959a88b9100c82527cfddc3f694ee/Challenge.lean\#L270-L280}{\emph{Challenge.lean}, Theorem~12.2}, accessed 12 December 2026) announces quasinilpotent examples for which
$V^k$ is transitive precisely when no prime in a prescribed set divides
$k$. In those examples, transitivity of $V^2$ implies transitivity of
every $V^{2^j}$. For $m>2$, the operator in Proposition~\ref{powers}
has a transitive square and loses transitivity at every power $k\ge m$.
For $m=2$, taking all primes in Lin's criterion gives the same set of
transitive exponents. Taking the empty prime set gives transitivity for
all nonconstant polynomials in that announcement. Theorem~\ref{main}
gives equality of norm-closed algebras for all nonconstant holomorphic
germs together with sector control and scalar growth.
Theorem~\ref{time} prescribes the generator
spectrum and the exact transition time along one contraction semigroup.

\Needspace{16\baselineskip}
\section{Common invariant subspaces and sets of times}\label{timesets}
Consider any semigroup as in Theorem~\ref{time}. For a nonempty set
$\Lambda\subset(0,\infty)$ let $G_\Lambda$ be the group of finite
integer combinations of its elements. Denote by $\mathcal A_\Lambda$
the norm-closed unital algebra generated by the $S(t)$ with $t\in\Lambda$.
The issue is that the group permits subtraction whereas the invariant
subspace condition permits only addition. We show that either
$G_\Lambda=d\mathbb Z$ with $d\ge\tau$ or the positive-time operators
already generate $\mathcal A(A)$.

\pdfbookmark[2]{Proof of Theorem F}{proofF}
\begin{proof}[Proof of Theorem~\ref{common}]
Always $\mathcal A_\Lambda\subseteq\mathcal A(A)$ by the exponential
series. The generator $A$ is transitive because each of its invariant
subspaces is invariant under $S(\tau/2)$. We first give two conditions
that imply equality of the algebras.

\topic{Two times with irrational ratio}
Suppose $s,t\in\Lambda$ and $s/t\notin\mathbb Q$. Let $\ell$ be a
bounded linear functional on $\BH(H)$ vanishing on $\mathcal A_\Lambda$.
The entire function $H_\ell(z)=\ell(e^{zA})$ satisfies
\[
 |H_\ell(z)|\le\norm\ell e^{\norm A|z|},\qquad
 H_\ell(ms+nt)=0\quad(m,n\in\mathbb N_0),
\]
where $\mathbb N_0=\{0,1,\ldots\}$. These zeros are distinct. At least
$(1+\lfloor R/(2s)\rfloor)(1+\lfloor R/(2t)\rfloor)$ are in $[0,R]$.
If $H_\ell$ were nonzero, divide out its zero at the origin and apply
Jensen's formula at radius $2R$ (or a slightly larger radius avoiding
zeros). Each zero in $|z|\le R$ contributes at least $\log 2$, while the
growth bound makes the total $O(R)$. This contradicts the quadratic
count. Differentiating $H_\ell=0$ at zero gives $\ell(A^j)=0$ for
every $j\ge0$. Hahn--Banach gives $\mathcal A_\Lambda=\mathcal A(A)$.

\topic{Rational ratios}
Assume all ratios are rational. Each nonempty finite $F\subseteq\Lambda$
generates $d_F\mathbb Z$ for a unique $d_F>0$. The positive integers
$t/d_F$, $t\in F$, have greatest common divisor one. Their nonnegative
integer combinations contain every sufficiently large integer. Indeed,
reduce modulo one generator $a$. The residues form a finite submonoid
of a group and hence a subgroup, which is all of $\mathbb Z/a\mathbb Z$
by the gcd condition. Choose one representative of each class in the
monoid and add multiples of $a$.

Suppose some $d_F<\tau$ and put $B=S(d_F)$. The preceding argument
gives $B^k\in\mathcal A_\Lambda$ for all $k\ge N$ for some $N\ge1$.
The spectrum of $B$ is an arc with arguments in
$[-\pi d_F/\tau,\pi d_F/\tau]\subset(-\pi,\pi)$. Enclose it in the
interior of a compact annular sector avoiding $(-\infty,0]$. Its
complement is connected. By Runge's theorem, polynomials $p_j$ approximate
$z^{-N}d_F^{-1}\operatorname{Log}z$ uniformly there. Using a contour
inside this sector around the spectrum gives
\[
         B^Np_j(B)\longrightarrow d_F^{-1}\operatorname{Log}B=A
                 \qquad\text{in norm}.
\]
For the last equality apply the composition rule to
$\operatorname{Log}(e^{d_F z})=d_Fz$ on a neighborhood of $\sigma(A)$.
Only powers of index at least $N$ occur on the left. This gives
$\mathcal A_\Lambda=\mathcal A(A)$ again.

\topic{The discrete case}
It remains to consider $d_F\ge\tau$ for all finite $F$.
Fix $t_0\in\Lambda$ and take finite sets containing $t_0$.
Each $d_F=t_0/k$ with $1\le k\le t_0/\tau$, so there is a smallest
one, say $d=d_{F_0}$. Adjoining any $t\in\Lambda$ to $F_0$ can only
decrease the generator, and hence leaves it unchanged. Therefore
$G_\Lambda=d\mathbb Z$. Conversely, whenever $G_\Lambda=d\mathbb Z$
with $d\ge\tau$, each $S(t)$ for $t\in\Lambda$ is a positive power of
$S(d)$ and leaves the subspace $M_d$ of Theorem~\ref{time} invariant.
This completes the proof, including infinite sets of times.
\end{proof}

\topic{The algebra in the discrete case}
Let $\Gamma$ be the additive submonoid of $\mathbb N_0$ generated by
$\Lambda/d$. For $B=S(d)$, spectral mapping and von Neumann's inequality
give $\norm{p(B)}=\max_{\T}|p|$ since $\sigma(B)=\T$. Thus the disk
algebra calculus identifies $\mathcal A_\Lambda$ isometrically with
\[
     \{u\in A(\D):u^{(j)}(0)=0\text{ for }j\in\mathbb N_0\setminus\Gamma\}.
\]
Indeed, the products are exactly the monomials with exponents in $\Gamma$.
Taylor coefficients are continuous in the uniform norm, and the Fej\'er
sums converge uniformly while preserving the vanishing coefficients.

\subsection{All times preserving a given subspace}
For a nonzero proper closed subspace $M$ put
$\mathcal T(M)=\{t\ge0:S(t)M\subseteq M\}$.
A numerical semigroup is an additive submonoid of $\mathbb N_0$ with
finite complement.

\begin{prop}\label{exacttimes}
As $M$ varies, the sets $\mathcal T(M)$ are precisely
$\{0\}$ and $d\Gamma$ with $d\ge\tau$ and $\Gamma$ a numerical semigroup.
For $d\Gamma$ one can arrange
$\dim(M/S(nd)M)=n$ for every $n\in\Gamma$.
\end{prop}
\begin{proof}
If $\mathcal T(M)$ contains a positive time, apply Theorem~\ref{common}
to all its positive times. Dividing by the group generator $d$ gives
an additive submonoid of $\mathbb N_0$ generating $\mathbb Z$. A finite
subset already has gcd one, since a representation of $1$ uses finitely
many terms. The residue argument above gives cofiniteness.
Every line realizes $\{0\}$. Indeed an eigenspace of $S(t)$ for $t>0$
is $A$-invariant, so a nonzero one would be all of $H$. The spectrum in
Theorem~\ref{time} excludes a scalar operator.

For the converse let $B=S(d)$ and take $M_0$ with
$\dim(M_0/BM_0)=1$ from Theorem~\ref{time}. Choose $x\in M_0\setminus BM_0$.
Iterating $M_0=\C x\oplus BM_0$ gives
\[
 M_0=\operatorname{span}\{x,Bx,\ldots,B^{N-1}x\}\oplus B^NM_0
                    \qquad(N\ge1).
\]
Choose $N\ge1$ with every integer $\ge N$ in $\Gamma$, and set
\[
 M=\operatorname{span}\{B^jx:0\le j<N,\ j\in\Gamma\}+B^NM_0 .
\]
This is closed, nonzero and proper. For $n\in\Gamma$ addition gives
$B^nM\subseteq M$. For $n\notin\Gamma$ the displayed decomposition
shows that $B^nx\notin M$, although $x\in M$. If $n\in\Gamma$,
compare codimensions in $M_0$ along the two chains through $M$ and
$B^nM_0$. The equal finite dimensions of $M_0/M$ and $B^nM_0/B^nM$
cancel, leaving $\dim(M/B^nM)=n$.

Finally, if $s>0$ preserves $M$, Theorem~\ref{common} applied to $s,Nd$
gives $s/d=p/q$ in lowest terms. Then $S(s)^q=B^p$ and $p\in\Gamma$.
Invertibility of $S(s)$ makes the $q$ successive quotients between
$M$ and $B^pM$ isomorphic. Hence $p=q\dim(M/S(s)M)$, forcing $q=1$.
There are no additional times.
\end{proof}

For example, a single subspace is invariant exactly at times
$0,2\tau,3\tau,4\tau,\ldots$ by taking $d=\tau$ and
$\Gamma=\mathbb N_0\setminus\{1\}$.

\Needspace{27\baselineskip}
\pdfbookmark[1]{Statements and Declarations}{statements}
\section*{Statements and Declarations}
{\small
\noindent\textbf{Funding.} Daniel Kmita was financed in part by the
Coordena\c{c}\~ao de Aperfei\c{c}oamento de Pessoal de N\'ivel Superior
-- Brasil (CAPES) -- Finance Code 001. Carlos Lizama acknowledges support
from the Agencia Nacional de Investigaci\'on y Desarrollo (ANID), Chile,
through Fondo Nacional de Desarrollo Cient\'ifico y Tecnol\'ogico
(FONDECYT) grant 1260057.\par
\smallskip
\noindent\textbf{Competing interests.} The authors declare that they have
no competing interests.\par
\smallskip
\noindent\textbf{Data availability.} No datasets were generated or
analysed in this study.\par}

\pdfbookmark[1]{Use of artificial intelligence}{declaration}
\section*{Use of artificial intelligence}
The authors used ChatGPT 6.3 Astra (OpenAI) to develop mathematical
ideas, construct and check proofs, review the literature and prepare
the manuscript. The mathematical work included the construction
by fractional integration with a strict delay, the approximation
and resolvent estimates, the passage to the limit and the arguments
for holomorphic germs.  The authors
take full responsibility for the mathematical arguments, the
references and the final text.

\pdfbookmark[1]{References}{references}
\begingroup
\normalsize\raggedright
\newcommand{\DOI}[1]{\unskip\\\mbox{\href{https://doi.org/#1}{\small https://doi.org/#1}}}

\endgroup

\begin{thebibliography}{99}
\interlinepenalty=10000
\setlength{\itemsep}{9pt plus 1pt minus 1pt}
\setlength{\parskip}{0pt}
\bibitem{am}
C. Ambrozie and V. M\"uller,
\emph{Invariant subspaces for polynomially bounded operators},
J. Funct. Anal. \textbf{213} (2004), 321--345.
\DOI{10.1016/j.jfa.2003.12.004}

\bibitem{ab}
W. Arendt and C. J. K. Batty,
\emph{Tauberian theorems and stability of one-parameter semigroups},
Trans. Amer. Math. Soc. \textbf{306} (1988), 837--852.
\DOI{10.1090/S0002-9947-1988-0933321-3}

\bibitem{ars}
N. Aronszajn and K. T. Smith,
\emph{Invariant subspaces of completely continuous operators},
Ann. of Math. (2) \textbf{60} (1954), 345--350.
\DOI{10.2307/1969637}

\bibitem{atz}
A. Atzmon,
\emph{Operators which are annihilated by analytic functions and invariant subspaces},
Acta Math. \textbf{144} (1980), 27--63.
\DOI{10.1007/BF02392120}

\bibitem{bfp}
H. Bercovici, C. Foia\c{s} and C. Pearcy,
\emph{Dual Algebras with Applications to Invariant Subspaces and Dilation Theory},
CBMS Regional Conf. Ser. in Math. \textbf{56}, Amer. Math. Soc., Providence, RI, 1985.
\DOI{10.1090/cbms/056}

\bibitem{bsz}
L. Brown, A. Shields and K. Zeller,
\emph{On absolutely convergent exponential sums},
Trans. Amer. Math. Soc. \textbf{96} (1960), 162--183.
\DOI{10.1090/S0002-9947-1960-0142763-8}

\bibitem{brown}
S. W. Brown,
\emph{Some invariant subspaces for subnormal operators},
Integral Equations Operator Theory \textbf{1} (1978), 310--333.
\DOI{10.1007/BF01682842}

\bibitem{bcp79}
S. Brown, B. Chevreau and C. Pearcy,
\href{https://jot.theta.ro/jot/archive/1979-001-001/1979-001-001-008.html}{\emph{Contractions with rich spectrum have invariant subspaces}},
J. Operator Theory \textbf{1} (1979), 123--136.

\bibitem{bcp}
S. W. Brown, B. Chevreau and C. Pearcy,
\emph{On the structure of contraction operators. II},
J. Funct. Anal. \textbf{76} (1988), 30--55.
\DOI{10.1016/0022-1236(88)90047-X}

\bibitem{carleson}
L. Carleson,
\emph{Interpolations by bounded analytic functions and the corona problem},
Ann. of Math. (2) \textbf{76} (1962), 547--559.
\DOI{10.2307/1970375}

\bibitem{cpbook}
I. Chalendar and J. R. Partington,
\emph{Modern Approaches to the Invariant-Subspace Problem},
Cambridge Tracts in Math. \textbf{188}, Cambridge Univ. Press, Cambridge, 2011.
\DOI{10.1017/CBO9780511862434}

\bibitem{cg}
M. Contino and E. A. Gallardo-Guti\'errez,
\emph{A note on a Halmos problem},
Bull. Lond. Math. Soc. \textbf{56} (2024), 3681--3688.
\DOI{10.1112/blms.13159}

\bibitem{don}
W. F. Donoghue, Jr.,
\emph{The lattice of invariant subspaces of a completely continuous quasi-nilpotent transformation},
Pacific J. Math. \textbf{7} (1957), 1031--1035.
\DOI{10.2140/pjm.1957.7.1031}

\bibitem{enflo}
P. Enflo,
\emph{On the invariant subspace problem for Banach spaces},
Acta Math. \textbf{158} (1987), 213--313.
\DOI{10.1007/BF02392260}

\bibitem{exner}
G. R. Exner, Y. S. Jo and I. B. Jung,
\href{https://www.theta.ro/jot/archive/2001-045-002/2001-045-002-001.pdf}{\emph{Representations of $H^\infty(\D^N)$}},
J. Operator Theory \textbf{45} (2001), 233--249.

\bibitem{fjkp}
C. Foia\c{s}, I. B. Jung, E. Ko and C. Pearcy,
\emph{Transitive operators and a problem of Halmos},
Indiana Univ. Math. J. \textbf{56} (2007), 119--133.
\DOI{10.1512/iumj.2007.56.2948}

\bibitem{fm}
C. Foia\c{s} and W. Mlak,
\emph{The extended spectrum of completely non-unitary contractions and the spectral mapping theorem},
Studia Math. \textbf{26} (1966), 239--245.
\DOI{10.4064/sm-26-3-239-245}

\bibitem{fp}
C. Foia\c{s} and C. M. Pearcy,
\href{https://jot.theta.ro/jot/archive/1983-009-001/1983-009-001-010.pdf}{\emph{(BCP)-operators and enrichment of invariant subspace lattices}},
J. Operator Theory \textbf{9} (1983), 187--202.

\bibitem{fps}
C. Foia\c{s}, C. M. Pearcy and B. Sz.-Nagy,
\href{https://real.mtak.hu/212261/1/math_043_fasc_003_004_273-280.pdf}{\emph{Contractions with spectral radius one and invariant subspaces}},
Acta Sci. Math. (Szeged) \textbf{43} (1981), 273--280.

\bibitem{gr}
E. A. Gallardo-Guti\'errez and C. J. Read,
\emph{Operators having no non-trivial closed invariant subspaces on $\ell^1$: a step further},
Proc. Lond. Math. Soc. (3) \textbf{118} (2019), 649--674.
\DOI{10.1112/plms.12194}

\bibitem{halmos}
P. R. Halmos,
\emph{Ten problems in Hilbert space},
Bull. Amer. Math. Soc. \textbf{76} (1970), 887--933.
\DOI{10.1090/S0002-9904-1970-12502-2}

\bibitem{kato}
T. Kato,
\emph{Fractional powers of dissipative operators},
J. Math. Soc. Japan \textbf{13} (1961), 246--274.
\DOI{10.2969/jmsj/01330246}

\bibitem{kt}
Y. Katznelson and L. Tzafriri,
\emph{On power bounded operators},
J. Funct. Anal. \textbf{68} (1986), 313--328.
\DOI{10.1016/0022-1236(86)90101-1}

\bibitem{lom}
V. I. Lomonosov,
\emph{Invariant subspaces for the family of operators which commute with a completely continuous operator},
Funct. Anal. Appl. \textbf{7} (1973), 213--214.
\DOI{10.1007/BF01080698}

\bibitem{lyu99}
Yu. Lyubich,
\emph{Spectral localization, power boundedness and invariant subspaces under Ritt's type condition},
Studia Math. \textbf{134} (1999), 153--167.
\DOI{10.4064/sm-134-2-153-167}

\bibitem{lyu}
Yu. Lyubich,
\emph{The single-point spectrum operators satisfying Ritt's resolvent condition},
Studia Math. \textbf{145} (2001), 135--142.
\DOI{10.4064/sm145-2-3}

\bibitem{lv}
Yu. Lyubich and V\~u Qu\^{o}c Ph\'ong,
\emph{Asymptotic stability of linear differential equations in Banach spaces},
Studia Math. \textbf{88} (1988), 37--42.
\DOI{10.4064/sm-88-1-37-42}

\bibitem{mw}
F. Mainardi, A. Mura and G. Pagnini,
\emph{The $M$-Wright function in time-fractional diffusion processes: a tutorial survey},
Int. J. Differ. Equ. \textbf{2010} (2010), Article ID 104505.
\DOI{10.1155/2010/104505}

\bibitem{nz}
B. Nagy and J. Zem\'anek,
\emph{A resolvent condition implying power boundedness},
Studia Math. \textbf{134} (1999), 143--151.
\DOI{10.4064/sm-134-2-143-151}

\bibitem{vn}
J. von Neumann,
\emph{Eine Spektraltheorie f\"ur allgemeine Operatoren eines unit\"aren Raumes},
Math. Nachr. \textbf{4} (1951), 258--281.
\DOI{10.1002/mana.3210040124}

\bibitem{pisier}
G. Pisier,
\emph{A polynomially bounded operator on Hilbert space which is not similar to a contraction},
J. Amer. Math. Soc. \textbf{10} (1997), 351--369.
\DOI{10.1090/S0894-0347-97-00227-0}

\bibitem{pom}
Ch. Pommerenke, \emph{Boundary Behaviour of Conformal Maps},
Grundlehren Math. Wiss. \textbf{299}, Springer, Berlin, 1992.
\DOI{10.1007/978-3-662-02770-7}

\bibitem{ransford}
T. Ransford,
\emph{Letter to the editor: A short complex-variable proof of the Titchmarsh convolution theorem},
J. Fourier Anal. Appl. \textbf{25} (2019), 2697--2702.
\DOI{10.1007/s00041-019-09679-9}

\bibitem{read85}
C. J. Read,
\emph{A solution to the invariant subspace problem on the space $\ell_1$},
Bull. Lond. Math. Soc. \textbf{17} (1985), 305--317.
\DOI{10.1112/blms/17.4.305}

\bibitem{read86}
C. J. Read,
\emph{A short proof concerning the invariant subspace problem},
J. Lond. Math. Soc. (2) \textbf{34} (1986), 335--348.
\DOI{10.1112/jlms/s2-34.2.335}

\bibitem{read97}
C. J. Read,
\emph{Quasinilpotent operators and the invariant subspace problem},
J. Lond. Math. Soc. (2) \textbf{56} (1997), 595--606.
\DOI{10.1112/S0024610797005486}

\bibitem{sar}
D. Sarason,
\emph{Weak-star generators of $H^\infty$},
Pacific J. Math. \textbf{17} (1966), 519--528.
\DOI{10.2140/pjm.1966.17.519}

\bibitem{sv}
R. Schnaubelt and M. Veraar,
\emph{Regularity of stochastic Volterra equations by functional calculus methods},
J. Evol. Equ. \textbf{17} (2017), 523--536.
\DOI{10.1007/s00028-016-0365-z}

\bibitem{nagy}
B. Sz.-Nagy and C. Foia\c{s},
\emph{Harmonic Analysis of Operators on Hilbert Space},
North-Holland, Amsterdam, and Akad\'emiai Kiad\'o, Budapest, 1970.

\bibitem{titch}
E. C. Titchmarsh,
\emph{The zeros of certain integral functions},
Proc. Lond. Math. Soc. (2) \textbf{25} (1926), 283--302.
\DOI{10.1112/plms/s2-25.1.283}
\end{thebibliography}
\end{document}